\documentclass[reqno]{amsart}

\usepackage{verbatim}
\usepackage{graphicx}
\usepackage{amssymb}
\usepackage{color}
\newcommand\defeq{\stackrel{\scriptscriptstyle \text{def}}=}
\DeclareMathOperator{\tr}{tr}
\theoremstyle{plain}
\newtheorem{thm}{Theorem}[section]
\newtheorem{remark}[thm]{Remark}
\newtheorem{lemma}[thm]{Lemma}

\newtheorem{cor}[thm]{Corollary}

\numberwithin{equation}{section}

\newcommand{\beq}{\begin{eqnarray}}
\newcommand{\eeq}{\end{eqnarray}}
\newcommand{\beqno}{\begin{eqnarray*}}
\newcommand{\eeqno}{\end{eqnarray*}}

\allowdisplaybreaks

\begin{document}
\title[The Beris-Edwards system in dimension two]{Global well-posedness and eigenvalue preservation for the initial-boundary value problem of the co-rotational Beris-Edwards system with sixth-order potential in dimension two} %[short form]{long form}

% Author 1 Information

\author[J. Huang]{Jinrui Huang} %[short form]{long form}
\address{
School of Mathematics and Computational Science\\
Wuyi University\\
Jiangmen 529020, P.R. China}
\email{huangjinrui1@163.com}
\author[J. Lin]{Junyu Lin}
\address{Department of Mathematics\\ South China  University of Technology\\ Guangzhou,  Guangdong 510640, P.R. China}
\email{scjylin@scut.edu.cn}
\author[Q. Liu]{Qiao Liu}
\address{School of Mathematical Sciences\\
HNP-LAMA, Central South University\\
Changsha, Hunan 410083, P.R. China}
\email{liuqiaomath@csu.edu.cn; liuqao2005@163.com.}
\author[X. Xu]{Xiang Xu} %[short form]{long form}
% Address where research was carried out
\address{Department of Mathematics and Statistics\\ Old Dominion University\\ Norfolk, VA 23529, USA}
\email{x2xu@odu.edu}
% Email
%\urladdr{www.ms.uky.edu/~hineman/} % Web
\date{}
%for subject classification codes see http://www.ams.org/mathscinet/msc/msc2010.html

% Abstract should be 150 words for a short paper and 300 words for a long paper.
\begin{abstract}
In this paper, we investigate the co-rotational Beris--Edwards system, a hydrodynamic model describing the evolution of nematic liquid crystals. We consider the system with a general sixth-order bulk potential, which allows for the description of bulk biaxial nematic phases. More specifically, in dimension two, we establish the existence of global strong solutions to the associated initial-boundary value problem for arbitrary initial data, without imposing any smallness assumptions on the initial data. Furthermore, we analyze the preservation of the eigenvalue range for the $Q$-tensor. We show that the initial eigenvalue constraints are preserved under the evolution, which provides a rigorous justification for the physical consistency of the model.

\end{abstract}
\maketitle %arranges what you've just done in a nice way

\setcounter{section}{0} \setcounter{equation}{0}
%Title information
\section{Introduction}
Liquid crystals present an intermediate state of matter between those of liquids and crystalline phases. For the isotropic liquid, the orientation of the molecule is random. While, in a temperature region between the isotropic liquid and crystal states, liquid crystals exhibit a certain degree of orientational order. The most famous and classical models for static theories of liquid crystals are the Oseen-Frank model and the Ericksen model (see, e.g., \cite{chen-zhang,han,wang-zhang-zhang2,wang-zhang-zhang3}). In the framework of Ericksen's theory, a unit vector field $n(x) (\in \mathbb{S}^2:=\{n\in \mathbb{R}^3| |n|=1\})$ is introduced to be the average molecular orientation direction, and $f(\theta_m)$ is denoted to be the statistical distribution function of the molecular angle $\theta_m$. In order to measure the amount of orientational order, the usual measurement is the scalar order parameter $s_1$, given by:
\begin{eqnarray}
s_1=\frac12\int_B(3\cos^2\theta_m-1)f(\theta_m){\rm d}V.
\end{eqnarray}
When $s_1\equiv {\rm const.}$, the Ericksen model formally reduces to the Oseen-Frank model. The Oseen-Frank model is well suited for describing point defects in nematic liquid crystals, whereas the Ericksen model is capable of capturing not only point defects but also line and surface defects. However, the two models are both restricted to the uniaxial case.
\medskip

The most general nematic state is the biaxial state, which can be described by two unit director fields $n(x)$ and $m(x)$, and two corresponding order parameters $s_1(x)$ and $s_2(x)$. Since the director $m(x)$ is perpendicular to $n(x)$,  the system has one remaining degree of freedom. Mathematically, the Landau-de Gennes theory (see, e.g., \cite{gennes}) encodes the properties of a liquid crystal in a domain $\Omega$ in terms of a symmetric, traceless $3\times3$ matrix depending on $x\in\Omega$, called the $Q$-tensor order parameter:
\begin{eqnarray}
    Q=s_1(x)(n(x)\otimes n(x))+s_2(x)(m(x)\otimes m(x))-\frac13(s_1(x)+s_2(x))\mathbb{I}_3.
\end{eqnarray}
Here, $\mathbb{I}_3$ is the $3\times 3$ identity matrix. This framework provides the most general continuum model capable of describing both uniaxial and biaxial nematic phases.
%and successfully established the most general continuum theory for nematic liquid crystals which can account for both uniaxial and biaxial phases.
Generally, let $\rho(m)$ be the probability distribution function which gives the probability of finding molecules oriented in the direction $m\in \mathbb{S}^2$, then the $Q$-tensor can also be described by the second order moment of $\rho(x)$, since the first order moment is zero with the head to tail symmetry:
\begin{eqnarray}
    Q=\int_{\mathbb{S}^2}(m\otimes m-\frac13\mathbb{I}_3)\rho(m){\rm d}m,
\end{eqnarray}
where $\rho(m)\geq 0$, $\rho(m)=\rho(-m)$, $\int_{\mathbb{S}^2}\rho(m){\rm d}m=1$.
Let $\lambda_i$ and $e_i$, $i=1,2,3$ be the eigenvalues and the associated unit eigenvectors of $Q$, respectively. Then, spectral decomposition in matrix theory implies (see, e.g., Mottram and Newton \cite{Mottram})
\begin{eqnarray}
   Q=\lambda_ie_i\otimes e_i,\ \sum_i\lambda_i=0,\ \lambda_i=\int_{\mathbb{S}^2}(m\cdot e_i)^2\rho(m){\rm d}m-\frac13,
\end{eqnarray}
and $-\frac13\leq \lambda_i\leq \frac23$ since $0\leq \int_{\mathbb{S}^2}(m\cdot e_i)^2\rho(m){\rm d}m\leq 1$. Hence, it is easy to check that not every symmetric and traceless $3 \times 3$ matrix is a
physical $Q$-tensor, but only those whose eigenvalues range $\lambda_i$ in $[-\frac{1}{3},\frac23
]$.

\begin{itemize}
\item If $Q=0$, it is so called isotropic $\Longleftrightarrow \lambda_1=\lambda_2=\lambda_3$;
\item If $Q$ admits two equal non-zero eigenvalues, it is so called uniaxial, and furthermore, $Q$ can be written in the special form $Q=s\left(n\otimes n-\frac13\mathbb{I}_3\right)$, $s\in\mathbb{R}-\{0\}$, $n\in \mathbb{S}^2$; (Ericksen or Oseen-Frank model)
\item If $Q$ has three distinct eigenvalues, it is said to be biaxial, a biaxial $Q$-tensor can be represented in the special form $Q=s\left(n\otimes n-\frac13\mathbb{I}_3\right)+r\left(m\otimes m-\frac13\mathbb{I}_3\right)$, $s,r\in\mathbb{R}$ and $n,m\in \mathbb{S}^2$. (Landau-de Gennes model)
\end{itemize}
\smallbreak

In the Landau-de Gennes theory, the following energy  functional consisting of the elastic and bulk energy terms is defined \cite{gennes, Mottram}:
%Landau-de Gennes theory, one of the major reasons for awarding P.G. de Gennes a Nobel prize for physics in 1990s, introduced the following energy functional which consists of the elastic energy and the bulk energy \cite{gennes, Mottram}:
\begin{eqnarray}
    \mathcal{F}_{LG}[Q]=\int_{\Omega} f_{elasticity}(Q,\nabla Q)(x)+f_{bulk}(Q)(x){\rm d}x.
\end{eqnarray}
The most general form of the elastic energy is defined as follows:
\begin{eqnarray}
    \nonumber
    f_{elasticity}(Q,\nabla Q)&=&\frac12\sum_{i,j,k=1}^3\left[L_1\left(\frac{\partial Q_{ij}}{\partial x_k}\right)^2+L_2\frac{\partial Q_{ij}}{\partial x_j}\frac{\partial Q_{ik}}{\partial x_k}+L_3\frac{\partial Q_{ik}}{\partial x_j}\frac{\partial Q_{ij}}{\partial x_k}\right]
    \\&&
+\frac12\sum_{i,j,k,l=1}^3\left[L_4e_{lik}Q_{lj}\frac{\partial Q_{ij}}{\partial x_k}+L_5Q_{lk}\frac{\partial Q_{ij}}{\partial x_l}\frac{\partial Q_{ij}}{\partial x_k}\right],
\end{eqnarray}
where $L_i$ $(i=1,2,\cdots,5)$ are material-dependent elastic constants, and $e_{ijk}$ is the Levi-Civita symbol.
The bulk energy is conventionally given in a fourth-order form in the existing literature (see, e.g., \cite{Du-Hu-Wang-20, Paicu1, Paicu2, Schonbek}):
\begin{eqnarray}
    \tilde{f}_{bulk}(Q)=\frac{A}{2}\operatorname{tr}(Q^2)-\frac{B}{3}\operatorname{tr}(Q^3)+\frac{C}{4}\operatorname{tr}^2(Q^2).
\end{eqnarray}
The bulk term above dominates the disordering effects, which drive the nematic-isotropic phase transition. It requests to propose at least to an expansion truncated at the fourth
order to have a potential with multiple stable local minima. In fact, the features on Absolute Rotational Invariants (ARI) and the traceless constraint lead to a Landau expansion in terms of only two components: ${\rm tr}(Q^2)$ and ${\rm tr}(Q^3)$. Therefore, it is more natural to consider a bulk energy density (Landau potential) of sixth order. Furthermore, unlike the fourth-order potential, the sixth-order potential presented below predicts the existence of a bulk biaxial phase at sufficiently low temperatures (See \cite{Allender,Davis,1986,huang-lin-1})
\begin{eqnarray} \label{bulk}
    f_{bulk}(Q)=\tilde{f}_{bulk}(Q)+\frac{D}{5}\operatorname{tr}(Q^2)\operatorname{tr}(Q^3)+\frac{E}{6}\operatorname{tr}^3(Q^2)+\frac{F-E}{6}\operatorname{tr}^2(Q^3).
\end{eqnarray}
Here in \eqref{bulk}, $A,B,C,D,E,F$ are material-dependent and temperature-dependent constants and are assumed to be non-dimensional. The parameter $A=a(T-T*)$ is a
rescaled temperature, defined in terms of the temperature $T$, the characteristic supercooling temperature $T*$, and
a material-dependent constant $a> 0$.
%The $A$ term is to account for the temperature dependence $A=a(T-T*),$ here $a$ is a positive constant, $T$ is the temperature and $T*$ is a temperature close to the transition temperature.
The parameter $B$ accounts for the asymmetry with respect to $Q\leftrightarrow -Q.$ The parameter  $C$ accounts for the possibility of classical critical behaviour near the nematic-isotropic phase transition.  $E$ and $F-E$ are for the possibility of a biaxial phase \cite{1986}. The remainder terms are usually neglected in numerical simulations. Throughout this paper, we will use the Einstein summation convention.
\medskip

Define
\begin{eqnarray*}
    \mathcal{H}^Q=-\frac{\delta {\mathcal{F}_{LG}[Q]}}{\delta Q},
\end{eqnarray*}
subject to the constraint that $Q$ is symmetric and traceless. To carry out the variational calculation of $\frac{\delta {\mathcal{F}_{LG}[Q]}}{\delta Q}$ under the constraint that $Q$ belongs to the three-dimensional $Q$-tensor space $S^{(3)}_0$, defined by
$$
S_0^{(3)}=\big\{Q\in \mathbb{M}^{3\times3}:\, Q^T=Q, \,{\rm tr}(Q)=0\big\},
$$
we introduce the following functional with Lagrangian multipliers $\mu_0$ and $\mu_{ij}$ ($i,j=1, 2, 3$):
\begin{eqnarray*}
    \mathcal{L}^{\mu_0,\mu_{ij}}_{LG}[Q]=\mathcal{F}_{LG}[Q]+\mu_0\operatorname{tr}Q+\mu_{ij}(Q_{ij}-Q_{ji}).
\end{eqnarray*}
Direct calculations yield that
\begin{eqnarray}
      \frac{\delta \operatorname{tr}(Q^2)}{\delta Q_{ij}}=2Q_{ij}, \ \  \frac{\delta\operatorname{tr}(Q^3)}{\delta Q_{ij}}=3\Big(Q_{ik}Q_{kj}-\frac13\delta_{ij}\operatorname{tr}(Q^2)\Big).
\end{eqnarray}
Therefore, we have
\begin{eqnarray}
      \nonumber
      \frac{\delta f_{bulk}(Q)}{\delta Q_{ij}}&=&AQ_{ij}-B\Big(Q_{ik}Q_{kj}-\frac13\delta_{ij}\operatorname{tr}(Q^2)\Big)+CQ_{ij}\operatorname{tr}(Q^2)+\frac{2D}{5}Q_{ij}\operatorname{tr}(Q^3)
      \\&& \nonumber
      +\frac{3D}{5}\operatorname{tr}(Q^2)\Big(Q_{ik}Q_{kj}-\frac13\delta_{ij}\operatorname{tr}(Q^2)\Big)+E\operatorname{tr}^2(Q^2)Q_{ij}
      \\&&
      +(F-E)\operatorname{tr}(Q^3)\Big(Q_{ik}Q_{kj}-\frac13\delta_{ij}\operatorname{tr}(Q^2)\Big), \qquad 1\leq i, j\leq 3.
\end{eqnarray}
\smallbreak

The most well-known hydrodynamic
$Q$-tensor model was proposed by Beris and Edwards \cite{Beris}. We now introduce the initial-boundary value problem for the Beris-Edwards model:
\begin{equation}\label{BE-2d}
\begin{aligned}
\begin{cases}
u_t + u \cdot \nabla u + \nabla P = \mu\Delta u+ \nabla \cdot ( \sigma^a + \sigma^d -\mathcal{S}_Q(\mathcal{H}^Q)),   \quad & \mathrm{ in } \ \Omega\times (0,+\infty),\\
Q_t + u \cdot \nabla Q+Q\cdot W- W\cdot Q = \Gamma \mathcal{H}^Q+\mathcal{S}_Q(\mathbb{D}), & \mathrm{ in } \ \Omega\times (0,+\infty),\\
\operatorname{div} u = 0,& \mathrm{ in }\ \Omega\times (0,+\infty),\\
(u,Q)=(0,Q_0(x)), & \mathrm{ on } \ \partial\Omega\times [0,+\infty),\\
%(u,Q)=(0,\tilde{Q}(x)),\ \tilde{Q}(x)=Q_0(x)|_{\partial\Omega}, & \mathrm{ on } \ \partial\Omega\times [0,+\infty),\\
(u,Q)|_{t=0}=(u_0(x),Q_0(x)), & \mathrm{ in } \ \Omega.
\end{cases}
\end{aligned}
\end{equation}
Here, %$\Omega\subset\mathbb{R}^2$ is a smooth and bounded domain,
$u:\Omega\times [0,+\infty)\mapsto \mathbb{R}^3$ represents the velocity field of the fluid, $Q:\Omega\times [0,+\infty)\mapsto S_0^{(3)}$ represents the order parameter, $P(x,t):\Omega\times [0,+\infty)\mapsto \mathbb{R}$ is the pressure function, and
\begin{eqnarray*}
    &&\Gamma>0, \; \mu>0, \; \sigma^a=Q\cdot \mathcal{H}^Q-\mathcal{H}^Q\cdot Q,
    \\&& \sigma^d_{ij}=-\frac{\partial {\mathcal{F}}_{LG}[Q]}{\partial Q_{kl,j}}Q_{kl,i}, \;
\mathbb{D}_{ij}=\frac{u_{i,j}+u_{j,i}}{2},\; W_{ij}=\frac{u_{i,j}-u_{j,i}}{2}, \quad 1\leq i,j\leq 3,
    \\&&
    S_Q(\mathbb{D})=\xi\left[\Big(Q+\frac13\mathbb{I}_3\Big)\cdot \mathbb{D}+\mathbb{D}\cdot\Big(Q+\frac13\mathbb{I}_3\Big)-2\Big(Q+\frac13\mathbb{I}_3\Big)(\mathbb{D}:Q)\right].
\end{eqnarray*}

%{\color{red}Here and throughout the paper, for any $R, Q\in\mathbb{M}^{3\times 3}$, $R: Q$ or $(R,Q)$ denotes the inner product of $R$ and $Q$.}
System (\ref{BE-2d}) describes the complex interplay between the fluid flow and the orientational alignment of liquid crystal molecules, and has received considerable attention from both mathematicians and physicists in recent years. The mathematical analysis of the Beris-Edwards system was initiated by Paicu and Zarnescu in the seminal works \cite{Paicu1,Paicu2}. In these papers, the authors established the global existence of weak solutions to the Cauchy problem in $\mathbb{R}^n$ for $n=2,3$. Furthermore, they obtained higher-order global regularity and weak-strong uniqueness in dimension two; see \cite{Paicu2} for the case $\xi=0$ and \cite{Paicu1} for sufficiently small $|\xi|$. Subsequent developments were made by Huang and Ding \cite{huang-ding}, who generalized the elastic energy functional from the one-constant case involving only $L_1$ to the more general setting with elastic coefficients $L_1$, $L_2$, and $L_3$. Later, Feireisl et al. \cite{F, F2} established the global existence of weak solutions for an non-isothermal system with a singular potential in periodic domain. The existence, regularity and strict physicality of global weak solutions of the corresponding
isothermal co-rotational Beris-Edwards system under periodic settings were established in \cite{Wilkson}. In 2019, Liu, Wu, and Xu \cite{liu-wang} established the global well-posedness of weak solutions to the Beris-Edwards system with anisotropic elastic energy ($L_i\neq 0$ for $i=1,2,3,5$), under the assumption that the initial $L^\infty$-norm of the $Q$-tensor is sufficiently small. Regarding the well-posedness of strong solutions, Abels, Dolzmann, and Liu \cite{Abel1,Abel2} established existence of global weak solutions and local well-posedness with high regularity under various boundary conditions in both the co-rotational case $\xi=0$ and the non-corotational case $\xi\neq 0$. Shortly afterwards, for periodic boundary conditions, Cavaterra, Rocca, Wu, and Xu \cite{cewx} proved the global well-posedness of strong solutions for general $\xi$ in two dimensions, without any smallness assumption on the initial data. Then, Xiao \cite{Xiao} established the global well-posedness with small initial data for small data for co-rotational case with $S_Q=0$ in dimension three.  %Meanwhile, Huang and Ding \cite{huang-ding} derived higher-order energy estimates for the three-dimensional Cauchy problem under the assumption of large fluid viscosity.
Furthermore, decay estimates for the Cauchy problem were investigated by Schonbek and Shibata \cite{Schonbek}. It should be pointed out that the local existence of strong solutions for the general Beris--Edwards system with anisotropic elastic energy and general $\xi$ was first established by Liu and Wang \cite{liu-wang} in 2018 for a boundary value problem with inhomogeneous boundary conditions for $Q$, where a compatibility condition was introduced. Very recently, Hieber, Hussein, and Wrona \cite{Hieber} established global well-posedness for small initial data in a bounded domain in dimension three within an $L^2$-$L^p$ framework for $p>\frac{4}{4-n}$, without any restriction on $\xi$. Motivated by these works, we observe that the global well-posedness of strong solutions for the boundary value problem in $\mathbb{R}^2$ without smallness assumptions on the initial data remains open. On the other hand, it should also be noted that Wu, Xu, and Zarnescu in \cite{Wu-Xu-Zarnescu} were the first to study the preservation of the eigenvalue range and the dynamical emergence of defects in the limit of large Ericksen number. We refer the interested reader to the survey articles \cite{Xu,Z} for a more comprehensive overview of the literature in this area.

\medskip

It is worth noting that the aforementioned works mainly focused on bulk energies with a fourth-order potential, whereas the mathematical analysis of sixth-order bulk energies remains largely unexplored. Such models have attracted considerable attention in the physics literature; see, for instance, \cite{Allender,1986} and the references therein. In 2022, Huang and Lin \cite{huang-lin-1} investigated two important issues related to maximally biaxial nematic liquid crystals associated with a sixth-order bulk energy: the orientability of $Q$-tensor fields and the asymptotic behavior of approximate solutions $Q_\varepsilon$ to the $Q$-tensor flow in $\mathbb{R}^3$:
\begin{equation}\begin{cases}\label{0.4}
\frac{\partial Q_\epsilon}{\partial t}-\triangle {Q_\epsilon}=-\frac{1}{\epsilon^2}\frac{\delta f_{bulk}(Q_\epsilon)}{\delta Q_\epsilon}\ \ \mbox{in}\ \ \mathbb{R}^3\times (0,+\infty), \ \ \\
Q_\epsilon(x,0)=Q_0(x) \ \ \ \ \mbox{in}\ \ \mathbb{R}^3.
\end{cases}\end{equation}
Moreover, the authors generalized several results previously established for uniaxial nematic liquid crystals in \cite{BZ1,laux-liu,WWZ1} to the class of maximally biaxial nematic liquid crystals. More recently, McLauchlan, Han, Langer, and Majumdar \cite{Majumdar-Physica} studied equilibrium configurations of nematic liquid crystals in spherical droplets subject to strong radial anchoring, within the Landau--de Gennes framework incorporating a sixth-order bulk potential.

\medskip

Recall that, according to the physical interpretation of $Q$-tensors, their eigenvalues characterize important features of the orientational order of liquid crystal molecules. It is therefore of considerable interest to understand how the fluid dynamics affect the evolution of the eigenvalues of the $Q$-tensor. Partially motivated by this question, Wu, Xu, and Zarnescu \cite{Wu-Xu-Zarnescu} proved that certain eigenvalue constraints imposed on the initial data $Q_0$ are preserved by the Cauchy problem associated with $\eqref{BE-2d}_{1,2,3}$ in $\mathbb{R}^3$ and on the torus $\mathbb{T}^3$, under the assumptions $L_2=L_3=L_4=L_5=\xi=0$ and $D=E=F=0$.
In addition, as pointed out in \cite{Wu-Xu-Zarnescu}, such eigenvalue constraints fail to be preserved in the non-corotational case for all $\xi\neq0$, due to the influence of the fluid flow on the $Q$-tensor dynamics. Subsequently, Contreras, Xu, and Zhang \cite{CXW19} developed a more direct approach to obtain analogous eigenvalue-preservation results, which applies not only to the whole-space setting but also to bounded domains.

\medskip

In this paper, we consider the following reductions of the original system:
\medskip

${\rm (i)}\ L_2=L_3=L_4=L_5=0$ (Dirichlet energy), $\xi=0$ (the co-rotational case).
\medskip

${\rm (ii)}$ Assume that
\beq
    E>0,\ \   5E+F> 0, %{\color{red}\quad F-E\geq 0, \ 2(F-E)\leq E,}
\eeq where $E>0$ is imposed to ensure the stability of the sixth-order bulk potential, as discussed in \cite{Majumdar-Physica}.
\medskip

In this framework, we consider global well-posedness results for the initial-boundary value problem associated with system \eqref{BE-2d}, where $\Omega$ is a bounded smooth domain in $\mathbb{R}^2$. We also investigate whether eigenvalue constraints imposed on the initial $Q$-tensor are preserved as time evolves.
We begin by observing that, under assumptions {\rm (i)}--{\rm (ii)}, system \eqref{BE-2d} can be rewritten as
\begin{equation}\label{eq-BE-2d}
\begin{aligned}
\begin{cases}
u_t + u \cdot \nabla u + \nabla P = \mu\Delta u+ \nabla \cdot (Q\cdot \mathcal{H}^Q-\mathcal{H}^Q\cdot Q-L_1 \nabla Q\odot\nabla Q),   \quad & \mathrm{ in } \ \Omega\times (0,+\infty),\\
Q_t + u \cdot \nabla Q+Q\cdot W- W\cdot Q = \Gamma \mathcal{H}^Q, & \mathrm{ in } \ \Omega\times (0,+\infty),\\
\operatorname{div} u = 0,& \mathrm{ in }\ \Omega\times (0,+\infty),\\
(u,Q)=(0, Q_0(x)), & \mathrm{ on } \ \partial\Omega\times [0,+\infty),\\
%(u,Q)=(0,\tilde{Q}(x)),\ \tilde{Q}(x)=Q_0(x)|_{\partial\Omega}, & \mathrm{ on } \ \partial\Omega\times [0,+\infty),\\
(u,Q)|_{t=0}=(u_0(x),Q_0(x)), & \mathrm{ in } \ \Omega,
\end{cases}
\end{aligned}
\end{equation}
with
\begin{align*}
\mathcal{H}_{ij}^Q =& L_1 \Delta Q_{ij}+\widetilde{\mathcal{G}}_{ij}, \qquad 1\leq i, j\leq 3,
\end{align*}
where
\begin{align*}
\widetilde{\mathcal{G}}_{ij}
=&
-AQ_{ij}+B\left(Q_{ik}Q_{kj}-\frac{1}{3}\delta_{ij}{\operatorname{tr}}(Q^2)\right)-CQ_{ij}\operatorname{tr} (Q^2)-\frac{2D}{5}Q_{ij}\operatorname{tr}(Q^3)
      \\& \nonumber
      -\frac{3D}{5}\operatorname{tr}(Q^2)\left(Q_{ik}Q_{kj}-\frac{1}{3}\delta_{ij}\operatorname{tr}(Q^2)\right)-E \operatorname{tr}^2(Q^2)Q_{ij}
      \\&
      -(F-E)\operatorname{tr}(Q^3)\left(Q_{ik}Q_{kj}-\frac{1}{3}\delta_{ij}\operatorname{tr}(Q^2)\right), \qquad 1\leq i, j\leq 3.
\end{align*}

\begin{remark}
In our two-dimensional settings, the velocity field considered in \eqref{eq-BE-2d} can be viewed as a family of \emph{\textbf{2.5-dimensional}} solutions, obtained by restricting a three-dimensional flow to depend only on two spatial variables, say $x$ and $y$, see Section 2.3.1 of Majda and Bertozzi \cite{Majda}. Such solutions are also referred to as \emph{streak solutions}, see also Section 3.1 of Bedrossian, Germain, and Masmoudi \cite{Bedro}. In this setting, all unknowns are independent of the third spatial variable, i.e.,
$\partial_3 f(x,y)\equiv 0$, and hence the Laplacian reduces to
$\Delta=\partial_{11}+\partial_{22}$.
Consequently, equation $\eqref{eq-BE-2d}_1$ can be rewritten in the following form:
\begin{equation}
\begin{aligned}
\begin{cases}
\partial_t\tilde{u} + \tilde{u} \cdot \nabla_{x,y} \tilde{u} + \nabla_{x,y} P = \mu\Delta \tilde{u}+
\left(\begin{matrix} &\partial_j\left(Q_{1k}\mathcal{H}^Q_{kj}-\mathcal{H}^Q_{1k} Q_{kj}-L_1 \partial_1 Q_{kp}\partial_j Q_{kp}\right)\\
&
\partial_j\left(Q_{2k}\mathcal{H}^Q_{kj}-\mathcal{H}^Q_{2k} Q_{kj}-L_1 \partial_2 Q_{kp}\partial_j Q_{kp}\right)
\end{matrix}\right),   \\
\partial_t u_3+\tilde{u} \cdot \nabla_{x,y} u_3=\mu\Delta u_3+\partial_j\left(Q_{3k}\mathcal{H}^Q_{kj}-\mathcal{H}^Q_{3k}Q_{kj}\right).
\end{cases}
\end{aligned}
\end{equation}
where $u=(\tilde{u},u_3)$ and $j,k,p\in \{1,2,3\}$. Furthermore, the anti-symmetric part of the gradient of velocity $W$ is given by
\begin{equation}
W=\left(\begin{matrix}  0 & \frac{\partial_1u_2-\partial_2u_1}{2} & \frac{\partial_1u_3}{2} \\
                        \frac{\partial_2u_1-\partial_1u_2}{2}  &  0   &   \frac{\partial_2u_3}{2}  \\
                         -\frac{\partial_1u_3}{2} &  -\frac{\partial_2u_3}{2}  &   0\end{matrix}\right).
\end{equation}
Consequently, the resulting system is closed and consistent.
\end{remark}
%In $\R^2$, however, we need to make some necessary modifications for several terms inside the system (\ref{BE-2d}) in order to make it into a closed and consistent system.
%Since $u$ is a planar vector field in $\R^2$, $W$ is horizontal $2\times 2$-matrices, henceforth
%we assume that
%\begin{eqnarray} \label{reduction1}
%Q\cdot W:=
%Q\begin{pmatrix} W_{2\times2} & 0\\
%0 & 0\end{pmatrix},\ W\cdot Q:=
%\begin{pmatrix} W_{2\times2} & 0\\
%0 & 0\end{pmatrix}Q,
%\end{eqnarray}
%as tensors in $\mathbb{M}^{3\times3}$.
%The stress tensor $\nabla\cdot\left(\sigma^a+\sigma^d\right)$ is interpreted as a planar vector field in $\R^2$ given by
%\begin{eqnarray}
%    \nonumber
%    &&\nabla\cdot\left(\sigma^a+\sigma^d\right)
%    \\ \nonumber
%    &=&\nabla\cdot\left(Q\cdot \mathcal{H}^Q-\mathcal{H}^Q\cdot Q-L_1 \nabla Q\odot\nabla Q\right)
%    \\&:=&
%    \begin{pmatrix}&\sum\limits_{j=1}^2\partial_j\left(\sum\limits_{k=1}^3Q_{1k}\mathcal{H}^Q_{kj}\right)-\sum\limits_{j=1}^2\partial_j\left(\sum\limits_{k=1}^3\mathcal{H}^Q_{1k}Q_{kj}\right)
%    -L_1\sum\limits_{j=1}^2\partial_j\left(\sum\limits_{k,p=1}^3\partial_1Q_{kp}\partial_jQ_{kp}\right)\\
%    &\sum\limits_{j=1}^2\partial_j\left(\sum\limits_{k=1}^3Q_{2k}\mathcal{H}^Q_{kj}\right)-\sum\limits_{j=1}^2\partial_j\left(\sum\limits_{k=1}^3\mathcal{H}^Q_{2k}Q_{kj}\right)
%    -L_1\sum\limits_{j=1}^2\partial_j\left(\sum\limits_{k,p=1}^3\partial_2Q_{kp}\partial_jQ_{kp}\right)
%    \end{pmatrix}.
%\end{eqnarray}

%\medskip

Before presenting our main results, we recall that it was observed in \cite{liu-wang} that system \eqref{BE-2d} can be reformulated in the following abstract form:
\begin{eqnarray}\label{operator-E}
    \frac{\rm{d}}{{\rm d}t}(u,Q)=\mathcal{E}(u,Q),
\end{eqnarray}
where $\mathcal{E}: H^1_{0,\sigma}(\Omega)\times H^2(\Omega;S_0^{(3)})\rightarrow H^{-1}_\sigma(\Omega)\times L^2(\Omega)$ is defined by
\begin{eqnarray}
    &&\left<\mathcal{E}(u,Q),(\psi,\Psi)\right> \nonumber
    \\&=&
    -\int_\Omega \left(-u\otimes u+\mu\nabla u+\sigma^a+\sigma^d\right):\nabla\psi \mathrm{d}x
    +\int_\Omega \left(-(u\cdot\nabla)Q-Q\cdot W+W\cdot Q+\Gamma \mathcal{H}^Q\right):\Psi \mathrm{d}x, \quad\quad
\end{eqnarray}
for all $(\psi,\Psi)\in H^1_{0,\sigma}(\Omega)\times L^2(\Omega;S_0^{(3)})$. Since \eqref{BE-2d}$_4$ imposes a time-independent boundary condition, it follows that
$\partial_t Q|_{\partial\Omega}=0$.
As a consequence, the trace of the second component of the right-hand side of \eqref{operator-E} is required to vanish on $\partial\Omega$. This compatibility condition motivates the definition of the following admissible class of initial data:
\footnote{We point out that $\mathcal{J}_0$ is not empty. In fact, for any $Q$ solving $\mathcal{H}^Q=0$ and any $u\in H^2_0(\Omega)$ with $\operatorname{div} u=0$, it holds $(u,Q)\in \mathcal{J}_0$. As it has been pointed out by Liu and Wang \cite{liu-wang},  such a compatibility condition is natural in the sense that it can not be disregarded by changing
the function spaces unless one considers very weak solutions.}
\begin{align}\label{compatibility}
\mathcal{J}_0=\{ (u_0,Q_0)\in H^1_{0,\sigma}(\Omega)\times H^2(\Omega;S_0^{(3)})|\  \mathcal{E}(u_0,Q_0)\in L^2_\sigma(\Omega)\times H_0^1(\Omega )\}.
\end{align}
\smallbreak

Now we state the main results of our paper.

\begin{thm}\label{th:1.1} {\rm {\bf(I) (Global Well-posedness)}}
Let $\left({u}_0(x),Q_0(x)\right)\in \mathcal{J}_0$, $Q_0(x)|_{\partial\Omega}\in H^{\frac52}(\partial\Omega)$, and assumptions (i)-(ii) hold.
Then the initial-boundary value problem \eqref{eq-BE-2d}, subject to the compatibility condition \eqref{compatibility}, admits a unique global strong solution $(u,P,Q)$ such that
\begin{align} \label{1.26}
\begin{array}{ll}
{u}\in L^\infty(0,+\infty;L^2_\sigma(\Omega)\cap H^2(\Omega)),\\
{u}_t\in L^\infty(0,+\infty;L^2_\sigma(\Omega))\cap L^2(0,+\infty; H^1_{0,\sigma}(\Omega)),\\
Q\in L^\infty(0,+\infty;H^3(\Omega;S_0^{(3)})),\  %\Delta Q\in L^\infty(0,+\infty;H^1(\Omega;S_0^{(3)})),
\\
Q_t\in L^\infty(0,+\infty;H^1(\Omega;S_0^{(3)}))\cap L^2(0,+\infty;H^2(\Omega;S_0^{(3)})),\\
Q_{tt}, \nabla^2Q_t\in L^\infty(0,+\infty;L^2(\Omega;S_0^{(3)})),\ \nabla P\in L^\infty(0,+\infty;L^2(\Omega)).
\end{array}
\end{align}
{\rm {\bf (II) (Eigenvalue preservation of the initial data)}} If we further assume
\begin{align}
  &0\leq A\leq\frac{B^2}{24C}, \quad  B>0, \label{assumption-a}\\
  &3|F-E|<2E,                    \label{assumption-E}\\
  &|D|\leq \frac{\big(2E-3|F-E|\big)m}{3}, \qquad m\defeq \dfrac{B+\sqrt{B^2-24AC}}{12C}, \label{assumption-D}
\end{align}
and the initial data $Q_0$
satisfy
\begin{equation}\label{initial setting}
\lambda_i(Q_0(x))\in\Big[-\frac{B+\sqrt{B^2-24AC}}{12C},\frac{B+\sqrt{B^2-24AC}}{6C}\Big],
\qquad \forall x\in\Omega,\; 1\leq i\leq 3.
\end{equation}
Then for any $t\in (0,+\infty)$ and
$x\in\Omega$, the eigenvalues of the unique global strong solution $Q(x,t)$ stay in the same interval.

\end{thm}

Here and after, for the sake of simplicity, we always assume
$$
  \lambda_1(Q(x, t))\geq\lambda_2(Q(x, t))\geq\lambda_3(Q(x, t)),
  \quad\forall (x, t)\in\bar\Omega\times [0, +\infty)
$$
As an immediate consequence of Theorem \ref{th:1.1}, we get
\begin{cor}\label{Corollary-1}
The unique global strong
solution $(u(x,t), Q(x,t))$ to the hydrodynamic system satisfies
\begin{align}
\lambda_1(Q(x,t))&\leq\max\Big[\frac{B+\sqrt{B^2-24AC}}{6C},
\displaystyle\max_{\bar{\Omega}}\lambda_1(Q_0) \Big],\\
\lambda_3(Q(x,t))&\geq\min\Big[-\frac{B+\sqrt{B^2-24AC}}{12C},
\displaystyle\min_{\bar{\Omega}}\lambda_3(Q_0) \Big],
\end{align}
for any $t\in (0,+\infty)$ and $x\in\Omega$, provided \eqref{assumption-a}, \eqref{assumption-E} and \eqref{assumption-D} are satisfied.
\end{cor}

Further, it follows immediately from Corollary \ref{Corollary-1} that
\begin{cor}[Preservation of initial physicality]\label{Corollary-2}
Assume  \eqref{assumption-a}, \eqref{assumption-E} and \eqref{assumption-D} are valid. Under the stricter assumption
\begin{equation}
B\leq\max\{3A+2C, 4C\},
\end{equation}
the unique global strong
solution $(u(x,t), Q(x,t))$ to the hydrodynamic system satisfies
\begin{align}
\lambda_i(Q(x,t))\in \Big[-\frac13,\; \frac23\Big]
\end{align}
for any $t\in (0,+\infty)$ and $x\in\Omega$, provided
$$
  \lambda_i(Q_0(x))\in \Big[-\frac13,\; \frac23\Big], \quad\forall x\in\Omega.
$$
\end{cor}

\begin{remark}
If we restrict ourselves to the maximally biaxial case (see \cite{huang-lin-1}),
\begin{equation}
Q=r(n\otimes n-m\otimes m),
\end{equation}
where $n,m\in\mathbb{S}^2$ satisfy $n\cdot m=0$, then
\begin{equation}\label{trace}
{\rm tr}(Q^2)=2r^2,\qquad {\rm tr}(Q^3)=0.
\end{equation}
Indeed, a direct computation shows that
$$
Q^2=r^2(n\otimes n+m\otimes m),
\qquad
Q^3=r^2Q.
$$
Since $Q$ is traceless, \eqref{trace} follows immediately. Consequently, the bulk potential derivative simplifies to
\begin{equation}\label{bulk-1}
\frac{\delta f_{\rm bulk}(Q)}{\delta Q_{ij}}
=AQ_{ij}+C{\rm tr}(Q^2)Q_{ij}
+E{\rm tr}^2(Q^2)Q_{ij}.
\end{equation}
In particular, the contribution involving ${\rm tr}(Q^3)$ vanishes identically, and henceforth assumptions \eqref{assumption-E} and \eqref{assumption-D} are no longer needed in the maximally biaxial setting.
\end{remark}

{\textbf{Notations}: On $S_0^{(3)}$, we define the inner product
$(Q,P)=\operatorname{tr}(Q^{T}P)=\operatorname{tr}(QP)$, and the associated Frobenius norm
$|Q|=\sqrt{\operatorname{tr}(Q^{2})}$. We also write $Q:P=\operatorname{tr}(QP)=Q_{ij}P_{ij}$.
Let $L^2_\sigma (\Omega):=\{u\in L^2(\Omega)| \operatorname{div} u=0 \text{ on } \Omega\}$ denote the space of the solenoidal vector field, and let $H^1_{0,\sigma} (\Omega):=\{u\in H^1_0(\Omega)| \operatorname{div} u=0 \text{ on } \Omega\}$.
We denote by $L^{p}(\Omega;S_0^{(3)})$ the space of $L^{p}$-functions on $\Omega$ taking values in $S_0^{(3)}$, equipped with the norm
$\|Q\|_{L^{p}}=\left(\int_{\Omega}|Q|^{p}\,\mathrm{d}x\right)^{1/p}$. More generally, we use $\|\cdot\|_{L^{p}}$ for the $L^{p}(\Omega)$-norm of tensor-valued functions when no confusion arises. The Sobolev space of $Q$-tensors, $H^{s}(\Omega; S_0^{(3)})$, is defined by $H^{s}(\Omega; S_0^{(3)}) =\big\{ Q:\Omega\mapsto S_0^{(3)} \mid Q_{ij}\in H^{s}(\Omega;\mathbb{R}) \, \forall i,j=1,2,3 \big\}$. We use the notation $M\lesssim N$ to indicate that there exists a generic constant $\bar{C}>0$, independent of time $t$, such that $M\leq \bar{C}N$. Finally, we write $u_{i,j}=\partial_{x_j}u_i$ and $u_{i,t}=\partial_t u_i$.

\medskip

\textbf{Outline of the paper}. The rest of the paper is organized as follows. Section 2 is devoted to a priori estimates and the proof of the well-posedness part of Theorem \ref{th:1.1}. Section 3 establishes the preservation of the eigenvalue range of the solution.

}
\medskip

\section{Global well-posedness for the initial-boundary value problem of the Beris-Edwards system}

\subsection{A priori estimates}
This part is devoted to the proof of a priori estimates for \eqref{eq-BE-2d}.
Let us introduce our strategy for the energy estimates. Compared to the periodic domain (see \cite{cewx}), the authors tested the equations (\ref{eq-BE-2d})$_1$ and (\ref{eq-BE-2d})$_2$ by $(\Delta u,\Delta \mathcal{H}^Q)$ and in which, integration by parts was applied without any restriction. Therefore, the cancellations of the system can be naturally found in the first order energy estimates. However, the presence of boundaries in our setting gives rise to additional boundary terms. As a consequence, both the choice of test functions and the application of integration by parts must be performed in a more delicate way.

\begin{center}{\bf The Scheme for the energy estimates}\end{center}
$$\underbrace{\|Q\|_{L_{x,t}^\infty}+\|(u,\nabla Q)\|_{L^\infty_tL^2_x}}_{{\rm Maximum\ Principle\ +Basic\ Energy\ Law}}\rightarrow \underbrace{\|Q_t\|_{L^\infty_tL^2_x}+\|\nabla u\|_{L^\infty_tL^2_x}+\|(u_t,\nabla Q_t)\|_{L^\infty_tL^2_x}}_{{\rm Cancellations}}\rightarrow \underbrace{\|(\nabla^2u,\nabla\Delta Q)\|_{L^\infty_tL^2_x}}_{{\rm Elliptic\ Operator}}$$
\smallbreak

To proceed, we recall some inequalities that will be frequently used in the subsequent proofs.
%
%\begin{lemma} \label{lem:inequalities}
%Let $\Omega$ be a bounded domain of $\mathbb{R}^2$ with smooth boundary.
%\begin{itemize}
%\item[(i)] Gagliardo-Nirenberg inequality:
%$\|v\|_{L^4}^2 \leq \tilde{C}  \|v\|_{L^2}\|v\|_{H^1}, \quad \forall v \in H^1(\Omega)$.
%    \item[(ii)] Ladyzhenskaya inequality: $\|v\|_{L^4}^2 \leq \tilde{C}  \|v\|_{L^2}\|\nabla v\|_{L^2}, \quad \forall v \in H_0^1(\Omega)$.
%    \item[(iii)] Agmon inequality: $\|f\|_{L^\infty}^2 \leq \tilde{C} \|f\|_{H^2} \|f\|_{L^2}, \quad \forall f \in H^2(\Omega)$.
%    \item[(iv)] Poincar\'e inequality: for $1 < q < +\infty$, $\|v\|_{L^q} \leq \tilde{C} \|\nabla v\|_{L^q}, \quad \forall v \in W_0^{1,q}(\Omega)$.
%    \item[(v)] Sobolev embeddings: for $1 < q < +\infty$, the embedding $H^1(\Omega) \hookrightarrow L^q(\Omega)$ is compact. Besides, $\|f\|_{L^\infty} \leq \tilde{C} \|f\|_{W^{1,q}}, \quad q > 2, \quad \forall f \in W^{1,q}(\Omega)$.
%\end{itemize}
%The constant $\tilde{C}$ in the above inequalities may depend on $\Omega$ and $q$.
%\end{lemma}

\begin{lemma} \label{nirenberg} $(${\rm Gagliardo-Nirenberg inequality} \cite{nirenberg}$)$
Let $\Omega\subset \mathbb{R}^n$ be an arbitrarily bounded domain with piecewise smooth boundaries. Suppose that $p$, $q$, $r$ are real numbers
and $j$, $m$ are integers such that $1\leq p,q,r\leq\infty$, $0\leq
j<m$. If $v\in {W^{m,p}(\Omega)}\cap {L^{q}(\Omega)}$, then
\beq
    \|D^{j}v\|_{L^{r}}\leq \tilde{C}\left(\|v\|_{L^{p}}+\|D^{m}v\|_{L^{p}}\right)^{\theta}\|v\|^{1-\theta}_{L^{q}},
\eeq
where $p\geq1$, $\frac{j}{m}\leq\theta\leq1$ and
\beq
    \frac{1}{r}-\frac{j}{n}=\theta\left(\frac{1}{p}-\frac{m}{n}\right)+(1-\theta)\frac{1}{q}.
\eeq
The positive constant $\tilde{C}$ depends on $n$, $j$, $m$, $r$, $p$, $q$, $\theta$ and $\Omega$. In particular, for any functions $v\in W^{1,p}_0(\Omega)$ or $v\in W^{1,p}(\Omega)$ with
$\int_{\Omega} v\, {\rm d}x=0$,  one has
\beq
    \|v\|_{L^r}\leq \tilde{C}\|\nabla v\|_{L^p}^\theta\|v\|_{L^q}^{1-\theta}.
\eeq
\end{lemma}
Then combining this lemma, the Poincar\'e inequality and the elliptic estimates with homogeneous Dirichlet boundary, one has, for any $g\in H_0^1(\Omega)\cap H^2(\Omega)$ with $\Omega\subseteq \mathbb{R}^2$, (see also \cite{yu})
\beq
    &&\|g\|_{L^4}\lesssim \|g\|_{L^2}^{\frac12}\|\nabla g\|_{L^2}^{\frac12},\  \|g\|_{L^6}\lesssim \|g\|_{L^2}^{\frac13}\|\nabla g\|_{L^2}^{\frac23},\
    \|\nabla^2 g\|_{L^2}\lesssim \|\Delta g\|_{L^2}, \label{laplace-1}
    \\ \label{laplace-2}
    &&
    \|\nabla g\|_{L^4}\lesssim \|\nabla g\|_{L^2}+\|\nabla g\|_{L^2}^{\frac12}\|\nabla^2 g\|_{L^2}^{\frac12}
    \lesssim
    \|\nabla g\|_{L^2}^{\frac12}\|\Delta g\|_{L^2}^{\frac12},
    \\&& \label{laplace-3}
    \|g\|_{L^\infty}\lesssim \|g\|_{L^2}^{\frac12}\|\Delta g\|_{L^2}^{\frac12}.
\eeq
The following lemma establishes a maximum principle for smooth solutions $(u,Q)$ of \eqref{eq-BE-2d}. The resulting $L_t^\infty L_x^\infty$ bound on $Q$ will play a crucial role in the derivation of the higher-order energy estimates later.

\begin{lemma}\label{lem-bdd-Q}
For $(u_0, Q_0) \in L^2(\Omega) \times H^1(\Omega; S_0^{(3)})$, let $u\in L^\infty(\mathbb{R}_+;L^2_\sigma(\Omega))\cap L^2(\mathbb{R}_+; H^1_{0,\sigma}(\Omega))$ and $Q\in L^\infty(\mathbb{R}_+;H^1(\Omega;S_0^{(3)}))\cap L^2(\mathbb{R}_+;H^2(\Omega;S_0^{(3)}))$ be a %weak
solution to system \eqref{eq-BE-2d}. If additionally $Q_0 \in L^\infty(\Omega; S_0^{(3)})$ and
the following condition holds
\begin{align}\label{E-F-geq-0}
E>0, \  \  5E+F> 0,
%E>\max\{0,-\frac{1}{5}F\},
\end{align}
%\begin{align}\label{E-F-geq-0}
%E>0\quad \text{ and }\quad F-E\geq0,
%\end{align}
%\begin{enumerate}
%      \item[(a).] $E>0$ and $F-E\geq0$;
%      \smallbreak
%
%      \item[(b).]  $E\leq 0$ and $F+5 E>0$,
%\end{enumerate}
then there exists a constant $M > 0$ depending on $\|Q_0\|_{L^\infty}$, $A, B, C, D, E$ and $F$, such that\footnote{We remark that from the proof below the constant $M$ can be chosen independently of $F$ if $F\geq 0$.}
\begin{align}\label{bdd-Q}
|Q(x, t)| \leq M, \quad \text{a.e.}\,  (x, t) \in \Omega \times \mathbb{R}_+.
\end{align}
\end{lemma}

\begin{proof}
Multiplying \eqref{eq-BE-2d}$_2$ by $Q_{ij}$ and summing over $1 \leq i,j \leq 3$, it holds that
\begin{align}\label{eq-Q2}
\partial_t |Q|^2 + u \cdot \nabla |Q|^2  = &\Gamma L_1\Delta |Q|^2 - 2\Gamma L_1|\nabla Q|^2 - 2\Big(A|Q|^2 -B\operatorname{tr}(Q^3) + C  \operatorname{tr}^2(Q^2)
\nonumber\\
 &\qquad\quad+D \operatorname{tr}(Q^2)\operatorname{tr}(Q^3) + E  \operatorname{tr}^3(Q^2)+(F-E)\operatorname{tr}^2(Q^3)\Big),
\end{align}
where we have used the following identity
\begin{align}
(Q\cdot W - W\cdot Q) : Q = 0, \quad \forall (x, t) \in \Omega \times \mathbb{R}_+,
\end{align}
due to the facts that $W$ is antisymmetric and $Q$ is symmetric.
For a positive constant $M (\geq\|Q_{0}\|_{L^{\infty}})$ to be determined, define $\phi(x,t) = (|Q|^2 - M^2)_+(x,t)=\max\{(|Q|^2 - M^2)(x,t), 0\}$ and thus $\phi(x,t)=0$, a.e. on $\partial\Omega$. From \eqref{eq-Q2}, $\phi$ satisfies
\begin{align}
   \nonumber
   \partial_t \phi^2 + u \cdot \nabla \phi^2 = &2\Gamma L_1(\Delta \phi)\phi - 4\Gamma L_1|\nabla Q|^2 \phi - 4\Big(A|Q|^2 -B\operatorname{tr}(Q^3)+C \operatorname{tr}^2(Q^2)
   \\
    &+D\operatorname{tr}(Q^2)\operatorname{tr}(Q^3)+ E  \operatorname{tr}^3(Q^2)+(F-E)\operatorname{tr}^2(Q^3)\Big)\phi.
\end{align}
Integrating the equation above over $\Omega$, and then using the boundary condition and the divergence free condition $\operatorname{div} u=0$, it holds that
\begin{align}\label{eq-phi2}
&\frac{d}{dt} \int_{\Omega} \phi^2 \,\mathrm{d}x + 4 \int_{\Omega} \mathbb{G}(Q)\phi\,\mathrm{d}x
%\nonumber\\
= -2\Gamma L_1 \int_{\Omega} (|\nabla \phi|^2 + 2|\nabla Q|^2 \phi)\,\mathrm{d}x\leq 0,
\end{align}
where
\begin{align*}
\mathbb{G}(Q):=A|Q|^2  -B\operatorname{tr}(Q^3)+C \operatorname{tr}^2(Q^2)
+D\operatorname{tr}(Q^2)\operatorname{tr}(Q^3)+ E  \operatorname{tr}^3(Q^2)+(F-E)\operatorname{tr}^2(Q^3).
\end{align*}
Let us turn to estimate the second term that contains $\mathbb{G}(Q)$. We first notice that by Lemma 1 in \cite{Majumdar},
one gets that for any $Q\in S_0^{(3)}$, it holds
\begin{align}\label{bi-parameter}
\operatorname{tr}^3(Q^2)-6\operatorname{tr}^2(Q^3)\geq 0,
\end{align}
i.e.,
$$
  |\operatorname{tr} (Q^3)|\leq \frac{1}{\sqrt{6}} \operatorname{tr}^{\frac{3}{2}} (Q^2)\leq \frac{1}{\sqrt{6}}\operatorname{tr} (Q^2) \operatorname{tr}^{\frac{1}{2}} (Q^2)=\frac{1}{\sqrt{6}}|Q|\operatorname{tr} (Q^2). $$
Then one has
\begin{align}\label{F+5E>0}
 E  \operatorname{tr}^3(Q^2)+(F-E)\operatorname{tr}^2(Q^3)\geq&
 \begin{cases}
 E  \operatorname{tr}^3(Q^2)\qquad\quad \text{ if } F-E\geq0,
 \\
 \frac{5E+F}{6} \operatorname{tr}^3(Q^2)\quad \ \text{ if } F-E<0,
  \end{cases}
  \nonumber\\
  :=& \widetilde{E} \operatorname{tr}^3(Q^2),
\end{align}
where $\widetilde{E}=\min\{E, \frac{5E+F}{6}\}>0$ due to the assumption $E>0,\  5E+F> 0$.
Now, by the Young inequality, we have for any $\zeta>0$,
\begin{align}
|B \operatorname{tr}(Q^3)| \leq& (\zeta^{\frac14}|Q|^{\frac32})(|B|\zeta^{-\frac14}|Q|^{\frac32})\leq \frac{\zeta}{4}  \operatorname{tr}^3(Q^2) + \frac{3 B^\frac{4}{3}}{4 \zeta^{\frac{1}{3}}} \operatorname{tr}(Q^2),
\\
|C| \operatorname{tr}^2(Q^2) \leq& \frac{\zeta}{4}  \operatorname{tr}^3(Q^2) + \frac{C^2}{ \zeta} \operatorname{tr}(Q^2),
\end{align}
and
\begin{align}
|D| \operatorname{tr}(Q^2) |\operatorname{tr}(Q^3)|
\leq&
\operatorname{tr}(Q^2)\Big(\frac{\zeta}{8}  \operatorname{tr}^2(Q^2) + \frac{2D^2}{\zeta} \operatorname{tr}(Q^2)\Big)
=\frac{\zeta}{8}  \operatorname{tr}^3(Q^2) + \frac{2D^2}{\zeta} \operatorname{tr}^2(Q^2)
\nonumber\\
\leq& \frac{\zeta}{4}  \operatorname{tr}^3(Q^2)+\frac{8D^4}{\zeta^3}\operatorname{tr}(Q^2),
\end{align}
so that it holds (by letting $\zeta=\widetilde{E}$)
\begin{align}
    \nonumber
\mathbb{G}(Q)\geq &A|Q|^2  -B\operatorname{tr}(Q^3)+C \operatorname{tr}^2(Q^2)
+D\operatorname{tr}(Q^2)\operatorname{tr}(Q^3)+ \widetilde{E} \operatorname{tr}^3(Q^2)
\\
\geq& \frac{\widetilde{E}}{4} \operatorname{tr}^3(Q^2) -\left(\frac{3 B^\frac{4}{3}}{4 \widetilde{E}^{\frac{1}{3}}}+\frac{C^2}{\widetilde{E}}+\frac{8D^4}{\widetilde{E}^3} -A\right)\operatorname{tr}(Q^2)
\nonumber\\
=& \frac{\widetilde{E}}{4} \operatorname{tr} (Q^2)
\left[\operatorname{tr}^2(Q^2)- \left(\frac{3 B^\frac{4}{3}}{4 \widetilde{E}^{\frac{1}{3}}}+\frac{C^2}{\widetilde{E}}+\frac{8D^4}{\widetilde{E}^3} -A\right)\frac{4}{\widetilde{E}}\right].
\end{align}
%and when  $E\leq 0, F+5E>0$,  (by letting $\zeta =\frac{F+5E}{6}$ and using \eqref{bi-parameter} and \eqref{F+5E>0})
%\begin{align*}
%\mathcal{G}(Q)\geq &A|Q|^2  -B\operatorname{tr}(Q^3)+C \operatorname{tr}^2(Q^2)
%+D\operatorname{tr}(Q^2)\operatorname{tr}(Q^3)+ (F+5E)\operatorname{tr}^2(Q^3)
%\\
%\geq &A|Q|^2  -B\operatorname{tr}(Q^3)+C \operatorname{tr}^2(Q^2)
%+D\operatorname{tr}(Q^2)\operatorname{tr}(Q^3)+ \frac{F+5E}{6}\operatorname{tr}^3(Q^2)
%\\
%\geq& \frac{F+5E}{24} \operatorname{tr}^3(Q^2) -\big(\frac{3\sqrt[3]{6} B^\frac{4}{3}}{4 (F+5E)^{\frac{1}{3}}}+\frac{6 C^2}{F+5E}+\frac{1728 D^4}{(F+5E)^3} -A\big)\operatorname{tr}(Q^2)
%\nonumber\\
%=& \frac{F+5E}{24}  \operatorname{tr}(Q^2) \Big(\operatorname{tr}^(Q^2) -\big(\frac{3\sqrt[3]{6} B^\frac{4}{3}}{4 (F+5E)^{\frac{1}{3}}}+\frac{6 C^2}{F+5E}+\frac{1728 D^4}{(F+5E)^3} -A\big) \frac{24}{F+5E}\Big).
%\end{align*}
  By choosing
\begin{align}
M = \max\Bigg\{&\|Q_{0}\|_{L^{\infty}}, \left(\Big(\frac{3 B^\frac{4}{3}}{4 \widetilde{E}^{\frac{1}{3}}}+\frac{C^2}{\widetilde{E}}+\frac{8D^4}{\widetilde{E}^3} -A\Big)\frac{4}{\widetilde{E}}\right)_+^{\frac{1}{4}}\Bigg\} \!> 0,
%\\
%&\Big(\big(\frac{3\sqrt[3]{6} B^\frac{4}{3}}{4 (F+5E)^{\frac{1}{3}}}+\frac{6 C^2}{F+5E}+\frac{1728 D^4}{(F+5E)^3} -A\big) \frac{24}{F+5E}\Big)_+^{\frac{1}{4}}\Bigg\} \!> 0,
\end{align}
it is easy to see that
\begin{align}
\int_{\Omega} \mathbb{G}(Q)\phi\mathrm{d}x\geq 0,
\end{align}
which together with \eqref{eq-phi2} yields that
\begin{align}
\frac{d}{dt}\| \phi\|_{L^2}^2 \leq 0.
\end{align}
Since $\phi(\cdot, 0) \equiv 0$ in $\Omega$, it follows that $\| \phi\|_{L^2}^2 = 0$.
This implies that $|Q(x,t)| \leq M $ for all $ (x,t) \in \Omega \times \mathbb{R}_{+}$, i.e., \eqref{bdd-Q} holds.
\end{proof}

%\newpage

\begin{lemma} \label{lem:basic_energy}
For any $t>0$, system \eqref{eq-BE-2d} has a Lyapunov functional
\begin{align}
\mathcal{E}(t)\stackrel{\mathrm{def}}{=} &
\int_{\Omega} \Big( \frac{1}{2} |u|^2 + \frac{L_1}{2} |\nabla Q|^2+f_{bulk}(Q)\Big) (\cdot, t) \mathrm{d}x.
\nonumber\\
=&\int_{\Omega} \Big( \frac{1}{2} |u|^2 + \frac{L_1}{2} |\nabla Q|^2 + \frac{A}{2} \operatorname{tr}(Q^2) -\frac{B}{3} \operatorname{tr} (Q^3) +\frac{C}{4} \operatorname{tr}^2(Q^2)
\nonumber\\
&\quad +\frac{D}{5} \operatorname{tr}(Q^2)\operatorname{tr}(Q^3)+\frac{E}{6} \operatorname{tr}^3(Q^2) +\frac{F-E}{6} \operatorname{tr}^2(Q^3)  \Big) (\cdot, t) \mathrm{d}x.
\end{align}
Let $(u,Q)$ be a smooth solution to system \eqref{eq-BE-2d}. Then it holds that
\begin{equation}\label{eq-L2-energy}
\frac{d}{dt} \mathcal{E}(t) + \mu \int_{\Omega} |\nabla u|^2 \mathrm{d}x + \Gamma \int_{\Omega} \operatorname{tr}((\mathcal{H}^Q)^2) \mathrm{d}x = 0.
\end{equation}
%{\color{red}
%Moreover, for a.e. $t\geq 0$, it holds that,
%\begin{align}\label{eq-L2-estimate}
%\|u(\cdot, t)\|_{L^2}^2 + L_1 \|Q(\cdot, t)\|_{H^1}^2 +\frac{\widetilde{E}}{6}\|Q(\cdot,t)\|_{L^6}^6+ \mu \!\int_0^t \|\nabla u(\cdot, s)\|_{L^2}^2 \mathrm{d}s + \Gamma L_1^2 \int_0^t \|\Delta Q(\cdot, s)\|_{L^2}^2 \mathrm{d}s \leq \tilde{C}e^{\tilde{C}t},
%\end{align}
%where  $\widetilde{E}$ is defined in \eqref{F+5E>0}, and the constant $\tilde{C}>0$ depends on $\mu, \Gamma, L_i$, $\Omega$, $A, B, C, D, E, F$ $\mathcal{E}(0)$ and $\|Q_0\|_{L^2}^2$.
%}
\end{lemma}

\begin{remark} \label{remark-new}
It is easy to see that \eqref{eq-L2-energy} and Lemma \ref{lem-bdd-Q} imply that for all $t\geq0$
\begin{align}\label{eq-L2-estimate}
\|u(\cdot, t)\|_{L^2}^2 + L_1 \|Q(\cdot, t)\|_{H^1}^2 +\mu \!\int_0^t \|\nabla u(\cdot, s)\|_{L^2}^2 \mathrm{d}s + \Gamma \int_0^t \|\mathcal{H}^Q(\cdot, s)\|_{L^2}^2 \mathrm{d}s \leq \tilde{C},
\end{align}
where  the constant $\tilde{C}>0$ depends on $\Omega$, $\mathcal{E}(0)$, $\|Q_0\|_{L^\infty}$, and coefficients of the system.
\end{remark}

\begin{proof}[Proof of Lemma \ref{lem:basic_energy}]
Multiplying \eqref{eq-BE-2d}$_1$ by $u$, integrating over $\Omega$ and applying integration by parts, and then summing with \eqref{eq-BE-2d}$_2$ multiplied by $-\mathcal{H}^Q$, taking trace, integrating over $\Omega$ and applying integration by parts, one obtains
\begin{align}\label{L2-esttimate-1}
& \frac{d}{dt} \mathcal{E}(t)
+ \mu \int_{\Omega} |\nabla u|^2 \mathrm{d}x + \Gamma  \int_{\Omega} \operatorname{tr} ((\mathcal{H}^Q)^2)\mathrm{d}x
\nonumber\\
=& \frac{d}{dt} \mathcal{E}(t)
+ \mu \int_{\Omega} |\nabla u|^2 \mathrm{d}x + \Gamma  \int_{\Omega} \operatorname{tr} \Big( L_1 \Delta Q
+\widetilde{\mathcal{G}}\Big)^2 \mathrm{d}x
\nonumber \\
=
 &
\underbrace{ \int_{\Omega} u\cdot\nabla Q_{ij} \widetilde{\mathcal{G}}_{ij} \mathrm{d}x}_{\overset{\mathrm{def}}{=}\mathcal{I} }
  +
  \underbrace{
 L_1 \int_{\Omega} u_i Q_{kl,i}\Delta Q_{kl} \mathrm{d}x}_{\overset{\mathrm{def}}{=} \mathcal{A}}
+
\underbrace{\int_{\Omega} ( - W_{i k} Q_{k j} + Q_{i k}  W_{k j} ) \mathcal{H}^Q_{ij} \mathrm{d} x }_{ \overset{\mathrm{def}}{=} \mathcal{B}
}
\nonumber\\
&+\int_{\Omega} (\nabla\cdot(Q\cdot \mathcal{H}^Q-\mathcal{H}^Q\cdot Q))\cdot u\mathrm{d}x
-L_1\int_{\Omega} (\nabla\cdot(\nabla Q\odot\nabla Q))\cdot u\mathrm{d}x,
\end{align}
where we have used the following facts from the boundary conditions $u=Q_t=0$ on $\partial\Omega$:
\begin{align}
\int_{\Omega}  (u\cdot\nabla) u\cdot u \mathrm{d}x=&
\int_{\Omega} \nabla P\cdot u\mathrm{d}x=0,
\\
- \int_{\Omega} \operatorname{tr}(Q_t \cdot \mathcal{H}^Q) \mathrm{d}x
=& \frac{d}{dt} \int_{\Omega} \big( \frac{L_1}{2} |\nabla Q|^2 +f_{bulk}(Q)\big)\mathrm{d}x
\nonumber\\
\nonumber
=&\frac{d}{dt} \int_{\Omega} \Big( \frac{L_1}{2} |\nabla Q|^2 + \frac{A}{2} \operatorname{tr}(Q^2) -\frac{B}{3} \operatorname{tr} (Q^3) +\frac{C}{4} \operatorname{tr}^2(Q^2)
\\
&\quad +\frac{D}{5} \operatorname{tr}(Q^2)\operatorname{tr}(Q^3)+\frac{E}{6} \operatorname{tr}^3(Q^2) +\frac{F-E}{6} \operatorname{tr}^2(Q^3) \Big) \mathrm{d}x.
\end{align}

Let us turn to estimate the terms on the right hand side of \eqref{L2-esttimate-1} step by step.
On one hand, by using the divergence free %incompressibility
condition and integration by parts, it is easy to see that $\mathcal{I}=0$. Due to the facts that  $Q$ is  symmetric and traceless, and  $\operatorname{div} u=0$, it holds that
\begin{align}
\mathcal{A}
=&L_1\int_{\Omega} u_i Q_{kl,i} \Delta Q_{kl}\mathrm{d}x
=-L_1\int_{\Omega} u_{i,j} Q_{kl,i}  Q_{kl,j}\mathrm{d}x
=L_1\int_{\Omega} (\nabla\cdot(\nabla Q\odot\nabla Q))\cdot u\mathrm{d}x.
\end{align}
On the other hand, using again integration by parts,  $Q$ and $\mathcal{H}^Q$ are symmetric and traceless, and  $\operatorname{div} u=0$, it holds that
\begin{align}
   \nonumber
   \mathcal{B}=&\int_{\Omega} \big( \frac{-u_{i,k}+u_{k,i}}{2} Q_{k j} + Q_{i k} \frac{u_{k,j}-u_{j,k}}{2} \big) \mathcal{H}^Q_{ij}\mathrm{d} x
    =\int_{\Omega} (Q_{ik}\mathcal{H}^Q_{kj}-\mathcal{H}^Q_{ik}Q_{kj}) u_{i,j}\mathrm{d}x
    \nonumber\\
   =&-\int_{\Omega} (\nabla\cdot(Q\cdot \mathcal{H}^Q-\mathcal{H}^Q \cdot Q))\cdot u\mathrm{d}x.
\end{align}
Inserting all equalities into \eqref{L2-esttimate-1}, one obtains \eqref{eq-L2-energy}.
\end{proof}

\medskip

Based on Lemmas \ref{lem-bdd-Q} and \ref{lem:basic_energy}, we have
\begin{lemma} \label{Q_t-lemma}
Let $(u, Q)$  be a smooth solution to system \eqref{eq-BE-2d}. Then it holds that
\begin{align}\label{eq-L2-Qt}
\int_{0}^{t} \|Q_t(\cdot,s)\|_{L^2}^2\mathrm{d}t\leq \tilde{C}, \qquad \forall\ t>0,
\end{align}
where  the constant $\tilde{C}>0$ depends on $\Omega$, $\mathcal{E}(0)$, $\|Q_0\|_{L^\infty}$, and coefficients of the system.
\end{lemma}

\begin{proof}
Let us multiply \eqref{eq-BE-2d}$_2$ by $Q_t$, integrate over $\Omega$, and apply integration by parts. By Lemmas \ref{lem-bdd-Q}-\ref{lem:basic_energy}, Remark \ref{remark-new} and the standard elliptic estimates for $Q$ with inhomogeneous Drichlet boundary condition, it is easy to check that
\begin{align} \label{Q-t}
 &\Gamma\frac{d}{dt}
\Big(\frac{L_1}{2}\|\nabla Q\|_{L^2}^2+\!\int_{\Omega}\! f_{bulk}(Q) \mathrm{d}x\Big)
+\|Q_t\|_{L^2}^2
\nonumber\\
=& \Gamma\frac{d}{dt} \Big[\frac{L_1}{2}\|\nabla Q\|_{L^2}^2+\!\int_{\Omega}\! \big(\frac{A}{2}\operatorname{tr}(Q^2)-\frac{B}{3} \operatorname{tr} (Q^3)+\frac{C}{4}\operatorname{tr}^2(Q^2)
\nonumber\\
&+D\operatorname{tr}(Q^2)\operatorname{tr} (Q^3)+\frac{E}{6} \operatorname{tr}^3(Q^2)+\frac{F-E}{6}\operatorname{tr}^2(Q^3)\big)\mathrm{d}x\Big]\!
+\|Q_t\|_{L^2}^2
\nonumber\\
=&-\int_{\Omega} u\cdot\nabla Q:Q_t\mathrm{d}x-\int_{\Omega} (Q\cdot W-W\cdot Q) :Q_t\mathrm{d}x
%+\int_{\Omega} \mathcal{S}_Q(D):Q_t\mathrm{d}x
\nonumber\\
\leq&\tilde{C}( \|u\|_{L^4}\|\nabla Q\|_{L^4} \|Q_t\|_{L^2} +M \|\nabla u\|_{L^2}\|Q_t\|_{L^2})
\nonumber\\
\leq &\tilde{C}( \|u\|_{L^2}^{\frac{1}{2}} \|\nabla u\|_{L^2}^{\frac{1}{2}}\|\nabla Q\|_{L^2}^{\frac{1}{2}} \|\nabla Q\|_{H^1}^{\frac{1}{2}} \|Q_t\|_{L^2}
+
\|\nabla u\|_{L^2}\|Q_t\|_{L^2})
\nonumber\\
\leq &\tilde{C}\|u\|_{L^2}^{\frac{1}{2}}\|\nabla u\|_{L^2}^{\frac{1}{2}} (1+\|\mathcal{H}^Q\|_{L^2}^{\frac{1}{2}}) \|Q_t\|_{L^2}+ \tilde{C}\|\nabla u\|_{L^2}\|Q_t\|_{L^2}\quad ({\rm standard\ elliptic\ estimates})
\nonumber\\
\leq &\tilde{C}\|\nabla u\|_{L^2}\|Q_t\|_{L^2}+\tilde{C}\|\nabla u\|_{L^2}^{\frac{1}{2}}\|\mathcal{H}^Q\|_{L^2}^{\frac{1}{2}} \|Q_t\|_{L^2}\quad ({\rm the\ Poincar\acute{e}\ inequality\ for}\ u)
\nonumber\\
\leq  &\varepsilon\|Q_t\|_{L^2}^2+\frac{\tilde{C}}{\varepsilon}\|\nabla u\|_{L^2}^2+\frac{\tilde{C}}{\varepsilon}\|\mathcal{H}^Q\|_{L^2}^2,
\end{align}
which, together with the energy inequality, implies \eqref{eq-L2-Qt} by choosing $\varepsilon>0$ sufficiently small. Here we have used the standard elliptic estimates for inhomogenous Dirichlet boundary condition to have
\begin{align} \label{Q-ellipitc}
    \|Q\|_{H^2}\leq \tilde{C}\left(\|\Delta Q\|_{L^2}+\|Q_0\|_{H^{\frac{3}{2}}(\partial\Omega)}\right)\leq\tilde{C}\left(\|\Delta Q\|_{L^2}+1\right),
\end{align} and the relation between $\Delta Q$ and $\mathcal{H}^Q$ yielded by Lemma \ref{lem-bdd-Q}:
\begin{align} \label{Q-H2}
    \|\Delta Q\|_{L^2}\leq \tilde{C}\left(\|\mathcal{H}^Q\|_{L^2}+\|\widetilde{\mathcal{G}}\|_{L^2}\right)\leq \tilde{C}\left[\|\mathcal{H}^Q\|_{L^2}+\left(\|Q\|_{L^\infty}+\|Q\|_{L^\infty}^5\right)|\Omega|\right]\leq\tilde{C}\left(\|\mathcal{H}^Q\|_{L^2}+1\right).
\end{align} Therefore, we complete the proof of Lemma \ref{Q_t-lemma} by choosing $\varepsilon$ small enough in (\ref{Q-t}) and then applying the Gronwall inequality.
\end{proof}

It is noted that the existence of local strong solutions to system \eqref{BE-2d} (with $D=E=F=0$) in three dimensions was established in \cite{liu-wang}. By making only minor modifications to the arguments therein, one can similarly obtain the local existence of strong solutions to \eqref{BE-2d}.
\begin{lemma} \label{local-existence} Under the assumptions of Theorem \ref{th:1.1}, there exists a positive time $T^*$ such that system (\ref{BE-2d})) with compatibility condition (\ref{compatibility}) admits a unique local strong solution, satisfying
\begin{eqnarray} \label{local}
    \nonumber&&u\in H^2(0,T^*;H^{-1}_\sigma(\Omega))\cap H^1(0,T^*;H^1_{0,\sigma}(\Omega))\cap L^\infty(0,T^*; H^2(\Omega)),
    \\&&
    Q\in H^2(0,T^*;L^2(\Omega;S^{(3)}_0))\cap H^1(0,T^*;H^2(\Omega;S^{(3)}_0))\cap L^\infty(0,T^*; H^3(\Omega;S^{(3)}_0)),
    \\&&\nonumber
    \nabla P\in L^\infty(0,T^{\ast};L^2(\Omega)).
\end{eqnarray}
\end{lemma}

We now derive the first and second order energy estimates. These estimates are crucial for the continuation argument that extends the local strong solution to a global one. Let us first rewrite (\ref{eq-BE-2d}) in the following form.
\begin{equation}\label{eq-BE-H-new}
\begin{aligned}
\begin{cases}
u_t + u \cdot \nabla u + \nabla \tilde{P} = \mu\Delta u-\nabla Q: \mathcal{H}^Q+\nabla \cdot (Q\cdot \mathcal{H}^Q-\mathcal{H}^Q\cdot Q),   \quad & \mathrm{ in } \ \Omega\times (0,+\infty),\\
Q_t + u \cdot \nabla Q+Q\cdot W- W\cdot Q = \Gamma \mathcal{H}^Q, & \mathrm{ in } \ \Omega\times (0,+\infty),\\
\operatorname{div} u = 0,& \mathrm{ in }\ \Omega\times (0,+\infty),\\
(u,Q)=(0,Q_0(x)), & \mathrm{ on } \ \partial\Omega\times [0,+\infty),\\
(u,Q)|_{t=0}=(u_0,Q_0), & \mathrm{ in } \ \Omega,
\end{cases}
\end{aligned}
\end{equation}
where $\tilde{P}=P-(f_{elasticity}(\nabla Q)+f_{bulk}(Q))$ since
\begin{align}
    \nonumber
    L_1\nabla\cdot(\nabla Q\odot \nabla Q)=&L_1\nabla Q:\Delta Q+L_1\nabla\left(\frac{|\nabla Q|^2}{2}\right)=\nabla Q:\mathcal{H}^Q-\nabla Q:\widetilde{\mathcal{G}}+L_1\nabla\left(\frac{|\nabla Q|^2}{2}\right)
    \\
    =&
    \nabla Q:\mathcal{H}^Q+\nabla\left[f_{elasticity}(\nabla Q)+f_{bulk}(Q)\right].
\end{align}

\begin{lemma} \label{lem-H1}
For any smooth solution $(u, Q)$ to problem \eqref{eq-BE-H-new}, the following uniform-in-time estimates are valid
\begin{align} \label{higher-order}
(I) \; &\left(\|\nabla u\|_{L^2}^2\!+\|u_t\|_{L^2}^2\!+\|Q_t\|_{H^1}^2\!+\|\mathcal{H}^Q\|_{L^2}^2\right)(t) \nonumber\\
&\qquad +\int_0^t\left(\|u_t\|_{H^1}^2
    +\|\nabla Q_t\|_{L^2}^2+\|\mathcal{H}^Q_t\|_{L^2}^2\right)(s)\mathrm{d}s\leq C_{\varepsilon_0}, \qquad\forall t>0; \\
 \label{4.31}
(II) \;  &Q\in L^\infty(0,+\infty;H^2(\Omega;S^{(3)}_0)).
\end{align}
Here in \eqref{higher-order}, $C_{\varepsilon_0}>0$ is a constant that depends on $\|u_0\|_{H^1}$, $\|Q_0\|_{H^2}$, $\|\mathcal{E}(u_0,Q_0)\|_{L^2_\sigma\times H_0^1}$, and coefficients of the system.
\end{lemma}

\begin{proof}[Proof of Lemma \ref{lem-H1}] The proof of (\ref{higher-order}) is divided into the following five steps.
\medskip

\noindent\textbf{Step 1. Estimate of $\|\nabla u\|_{L^2}$.} Using equation $\eqref{eq-BE-H-new}_{1}$  and the divergence free condition $\eqref{eq-BE-2d}_{3}$, we compute that
\begin{align}\label{H1-u}
\frac{\mu}{2} \frac{d}{dt} \| \nabla u \|_{L^2}^2
=& - \int_{\Omega} \mu \Delta u \cdot u_t \mathrm{d}x
\nonumber\\
=& - \int_{\Omega}  |u_t|^2 \mathrm{d}x  -\underbrace{\int_{\Omega}\nabla \tilde{P}\cdot u_t\mathrm{d}x}_{=0}
- \int_{\Omega} (u \cdot \nabla u) \cdot u_t \mathrm{d}x \nonumber\\
&-\int_{\Omega}
(u_{t}\cdot\nabla) Q: \mathcal{H}^Q \mathrm{d}x
+ \int_{\Omega} \partial_j (Q_{ik}H_{kj}-H_{ik}Q_{kj}) u_{i,t} \mathrm{d}x
%-\int_{\Omega} \nabla\cdot S_{Q}(H)\cdot u_t\mathrm{d}x
\nonumber\\
=& - \int_{\Omega}  |u_t|^2 \mathrm{d}x
+\sum_{m=1}^{3}I_{m}.
\end{align}
By using the H\"{o}lder inequality, Lemma \ref{nirenberg}, the Poincar\'{e} inequality, and the Young inequality, for any $\varepsilon>0$, it holds
\begin{align}
\label{eq-I-1}
I_1\leq& \|u\|_{L^4} \|\nabla u\|_{L^2}\|u_t\|_{L^4}
\leq \tilde{C} \|u\|_{L^2}^{\frac{1}{2}} \|\nabla u\|_{L^2}^{\frac{1}{2}} \|\nabla u\|_{L^2}\|u_t\|_{L^2}^{\frac{1}{2}}\|\nabla u_t\|_{L^2}^{\frac{1}{2}}
\nonumber\\
\leq& \tilde{C}   \|\nabla u\|_{L^2}^{2}\|u_t\|_{L^2}^{\frac{1}{2}}\|\nabla u_t\|_{L^2}^{\frac{1}{2}}
\leq \varepsilon (\|u_t\|_{L^2}^2+\|\nabla u_t\|_{L^2}^2)
+\frac{\tilde{C}}{\varepsilon}\|\nabla u\|_{L^2}^4.
\end{align}
By using the boundedness of $\|Q\|_{L^\infty}$ (see Lemma \ref{lem-bdd-Q}), it is easy to see that
\begin{align}
\nonumber
I_3= & -\int_{\Omega} (Q_{ik}\mathcal{H}^Q_{kj}-\mathcal{H}^Q_{ik}Q_{kj})u_{i,jt}\mathrm{d}x\leq \|Q\|_{L^\infty}\|\mathcal{H}^Q\|_{L^2} \|\nabla u_t\|_{L^2}
\nonumber\\
\leq& \tilde{C}  \|\mathcal{H}^Q\|_{L^2} \|\nabla u_t\|_{L^2}
\leq  \varepsilon \|\nabla u_t\|_{L^2}^2
+\frac{\tilde{C}}{\varepsilon} \|\mathcal{H}^Q\|_{L^2}^2,
\end{align}
To bound the term $I_2$, by using integration by parts and the incompressibility condition, the H\"{o}lder inequality, Lemma \ref{nirenberg}, (\ref{Q-ellipitc})-(\ref{Q-H2}), the Poincar\'{e} inequality and the Young inequality, it holds that
\begin{align}
\nonumber
I_2
\leq& \tilde{C}\|u_t\|_{L^4}\|\nabla Q\|_{L^4}\|\mathcal{H}^Q\|_{L^2}
\nonumber\\
\leq &\tilde{C} \|u_t\|_{L^2}^{\frac{1}{2}}\|\nabla u_t\|_{L^2}^{\frac{1}{2}}\| \nabla Q\|_{L^2}^{\frac{1}{2}} \|\nabla Q\|_{H^1}^{\frac{1}{2}}\|\mathcal{H}^Q\|_{L^2}
\nonumber\\
\leq &\tilde{C} \|u_t\|_{L^2}^{\frac{1}{2}}\|\nabla u_t\|_{L^2}^{\frac{1}{2}}\left(1+\|\Delta Q\|_{L^2}^{\frac{1}{2}}\right)\|\mathcal{H}^Q\|_{L^2}
\nonumber\\
\leq &\tilde{C} \|u_t\|_{L^2}^{\frac{1}{2}}\|\nabla u_t\|_{L^2}^{\frac{1}{2}}\left(1+\|\mathcal{H}^Q\|_{L^2}^{\frac{1}{2}}\right)\|\mathcal{H}^Q\|_{L^2}
\nonumber\\
\leq &\tilde{C} \|\nabla u_t\|_{L^2}\|\mathcal{H}^Q\|_{L^2}+\tilde{C} \|u_t\|_{L^2}^{\frac{1}{2}}\|\nabla u_t\|_{L^2}^{\frac{1}{2}}\|\mathcal{H}^Q\|_{L^2}^{\frac32}
\nonumber\\
\leq& \varepsilon \|\nabla u_t\|_{L^2}^2
+\frac{\tilde{C}}{\varepsilon}\|\mathcal{H}^Q\|_{L^2}^2(1+\|u_t\|_{L^2}^2).
\end{align}

In conclusion, by integrating (\ref{H1-u}) over $[\tau,t]$ and combining estimates of $I_1, I_2, I_3$, we have
\begin{align}\label{H1-u-1}
&\frac{\mu}{2} \| \nabla u (\cdot,t)\|_{L^2}^2+\int_\tau^t\|u_t\|_{L^2}^2\mathrm{d}s
\nonumber\\
\leq &\frac{\mu}{2} \| \nabla u (\cdot,\tau)\|_{L^2}^2+3\varepsilon\int_\tau^t \|u_t\|_{H^1}^2\mathrm{d}s+\frac{\tilde{C}}{\varepsilon}\int_\tau^t\left[\|\mathcal{H}^Q\|_{L^2}^2(1+\|u_t\|_{L^2}^2)+\|\nabla u\|_{L^2}^4\right]\mathrm{d}s
\end{align}

\medskip

\noindent\textbf{Step 2. Estimates of $\|\mathcal{H}^Q\|_{L^2}$ and  $\|Q_t\|_{L^2}$.}
On one hand, using  $\eqref{eq-BE-H-new}_2$, the boundary condition $Q_t|_{\partial\Omega}=0$ and integration by parts, one has
\beq
    \int_{\Omega} Q_t:\mathcal{H}^Q_t\mathrm{d}x=\int_{\Omega} Q_t:(L_1\Delta Q_t+\widetilde{\mathcal{G}}_t)\mathrm{d}x=-L_1\int_{\Omega} |\nabla Q_t|^2 \mathrm{d}x
    +\int_{\Omega} Q_t:\widetilde{\mathcal{G}}_t\mathrm{d}x.
\eeq Then it holds that
\begin{align}\label{H2-Q}
\frac{\Gamma}{2}\frac{d}{dt} \|\mathcal{H}^Q\|_{L^2}^2=&\Gamma\int_{\Omega} \mathcal{H}^Q: \mathcal{H}^Q_t\mathrm{d}x
=\int_{\Omega} (Q_t+u\cdot \nabla Q-W\cdot Q +Q\cdot W) :\mathcal{H}^Q_t\mathrm{d}x
\nonumber\\
=&
-L_1\int_{\Omega} |\nabla Q_t|^2 \mathrm{d}x
+\int_{\Omega} Q_t:\widetilde{\mathcal{G}}_t\mathrm{d}x
+\int_{\Omega} (u\cdot \nabla) Q:\mathcal{H}^Q_t\mathrm{d}x
-
\int_{\Omega} (W\cdot Q -Q\cdot W) :\mathcal{H}^Q_t\mathrm{d}x
\nonumber\\
=& -L_1\int_{\Omega} |\nabla Q_t|^2 \mathrm{d}x+ \sum_{m=1}^{3} J_{m},
\end{align}
By using the H\"{o}lder inequality, Lemma \ref{lem-bdd-Q}, the Poincar\'{e} inequality and the Young inequality, we can estimate $J_1, J_2$ and $J_3$ term by term as follows.
\begin{align}
      \nonumber
      J_1=& \int_{\Omega} Q_t:\Bigg[-AQ_{ij}+B\left(Q_{ik}Q_{kj}-\frac{1}{3}\delta_{ij}{\operatorname{tr}}(Q^2)\right)-CQ_{ij}\operatorname{tr} (Q^2)-\frac{2D}{5}Q_{ij}\operatorname{tr}(Q^3)
      \\& \nonumber
      -\frac{3D}{5}\operatorname{tr}(Q^2)\left(Q_{ik}Q_{kj}-\frac{1}{3}\delta_{ij}\operatorname{tr}(Q^2)\right)-E\left(\operatorname{tr}Q^2\right)^2Q_{ij}
     % \\&
      -(F\!-\!E)\operatorname{tr}(Q^3)\left(Q_{ik}Q_{kj}-\frac{1}{3}\delta_{ij}\operatorname{tr}Q^2\right)\Bigg]_t\mathrm{d}x
      \nonumber\\
      \leq& \tilde{C}[\|Q_t\|_{L^2}^2 +\|Q_t\|_{L^2}^2(\|Q\|_{L^\infty}+\|Q\|_{L^\infty}^4)]
      \leq \tilde{C} \|Q_t\|_{L^2}^2,
      \\ \nonumber
%%%%%%%%%%%%%%%%%%%%%%%%%%%%%%%%%%%%%%%%%%%%%%%%%%%
      J_2\leq & \|u\|_{L^4}\|\nabla Q\|_{L^4} \|\mathcal{H}^Q_t\|_{L^2}
      \leq \tilde{C}\|u\|_{L^2}^{\frac{1}{2}}\|\nabla u\|_{L^2}^{\frac{1}{2}}\|\nabla Q\|_{L^2}^{\frac{1}{2}}\|\nabla Q\|_{H^1}^{\frac{1}{2}} \|\mathcal{H}^Q_t\|_{L^2}
      \nonumber\\
      \leq& \tilde{C}\|u\|_{L^2}^{\frac{1}{2}}\|\nabla u\|_{L^2}^{\frac{1}{2}}(1+\|\mathcal{H}^Q\|_{L^2}^{\frac{1}{2}}) \|\mathcal{H}^Q_t\|_{L^2}
      \leq \tilde{C} \|\nabla u\|_{L^2}\|\mathcal{H}^Q_t\|_{L^2}+\tilde{C} \|\nabla u\|_{L^2}^{\frac{1}{2}} \|\mathcal{H}^Q\|_{L^2}^{\frac{1}{2}} \|\mathcal{H}^Q_t\|_{L^2}
      \nonumber\\
       \leq& \varepsilon \|\mathcal{H}^Q_t\|_{L^2}^2+\frac{\tilde{C}}{\varepsilon}(\|\nabla u\|_{L^2}^2+\|\mathcal{H}^Q\|_{L^2}^2),
\end{align}
and
\begin{align}
%%%%%%%%%%%%%%%%%%%%%%%%%%%%%%%%%%%%%%%%%%%%%%%%%%%
J_3\leq  \|\nabla u\|_{L^2}\|Q\|_{L^\infty}\|\mathcal{H}^Q_t\|_{L^2}
\leq \varepsilon \|\mathcal{H}^Q_t\|_{L^2}^2+\frac{\tilde{C}}{\varepsilon}\|\nabla u\|_{L^2}^2.
%%%%%%%%%%%%%%%%%%%%%%%%%%%%%%%%%%%%%%%%%%%%%%%%%%%
\end{align}
In conclusion, by integrating (\ref{H2-Q}) over $[\tau,t]$ and combining estimates of $J_1, J_2, J_3$, we have
\begin{align}\label{H2-Q-1}
\nonumber
    &\frac{\Gamma}{2}\|\mathcal{H}^Q(\cdot,t)\|_{L^2}^2+L_1\int_\tau^t\|\nabla Q_t\|_{L^2}^2{\rm d}s
    \\ \leq &\frac{\Gamma}{2}\|\mathcal{H}^Q(\cdot,\tau)\|_{L^2}^2+2\varepsilon\int_\tau^t\|\mathcal{H}^Q_t\|_{L^2}^2{\rm d}s
     +\frac{\tilde{C}}{\varepsilon}\int_\tau^t(\|\nabla u\|_{L^2}^2+\|\mathcal{H}^Q\|_{L^2}^2+\|Q_t\|_{L^2}^2){\rm d}s.
\end{align}

On the other hand, we obtain from $\eqref{eq-BE-H-new}_{2}$ and integration by parts that
\begin{align}\label{H2-Q-2}
\frac{1}{2}\frac{d}{dt} \|Q_t\|_{L^2}^2=&\int_{\mathbb{T}^2} Q_{tt}:Q_t\mathrm{d}x
=\int_{\Omega} (-u\cdot \nabla Q+W\cdot Q -Q\cdot W+\Gamma \mathcal{H}^Q)_t :Q_t\mathrm{d}x
\nonumber\\
=&
-\Gamma L_1\int_{\Omega} |\nabla Q_t|^2 \mathrm{d}x
+\Gamma\int_{\Omega} \widetilde{\mathcal{G}}_t:Q_t\mathrm{d}x
-\int_{\Omega} (u\cdot \nabla Q)_t :Q_t\mathrm{d}x
\nonumber\\
&+
\int_{\Omega} (W\cdot Q -Q\cdot W)_t :Q_t\mathrm{d}x
\nonumber\\
=&-\Gamma L_1\int_{\Omega} |\nabla Q_t|^2 \mathrm{d}x
+\sum_{m=4}^6 J_{m}.
\end{align}
Similarly as the procedure in $J_1-J_3$ and using integration by parts, one obtains
\begin{align}
J_4
\leq&\tilde{C}\|Q_t\|_{L^2}^2,
\\
%%%%%%%%%%%%%%%%%%%%%%%%%%%%%%%%%%%%%%%%%%%%%%%%%%%
J_5= & \int_{\Omega} (u_t\cdot\nabla Q):Q_t\mathrm{d}x+\underbrace{\int_{\Omega} (u\cdot\nabla Q_t):Q_t\mathrm{d}x}_{=0}\leq \|u_t\|_{L^4}\|\nabla Q\|_{L^2} \|Q_t\|_{L^4}
\nonumber\\
\leq& \|u_t\|_{L^2}^{\frac{1}{2}}\|\nabla u_t\|_{L^2}^{\frac{1}{2}}\| Q_t\|_{L^2}^{\frac{1}{2}}\|\nabla Q_t\|_{L^2}^{\frac{1}{2}}
\nonumber\\
\leq& \varepsilon (\|\nabla u_t\|_{L^2}^2+\|\nabla Q_t\|_{L^2}^2)+\frac{\tilde{C}}{\varepsilon}
(\| u_t\|_{L^2}^2+\| Q_t\|_{L^2}^2),
\end{align}
and
\begin{align}
%%%%%%%%%%%%%%%%%%%%%%%%%%%%%%%%%%%%%%%%%%%%%%%%%%%
J_6= & \int_{\Omega} (W_t\cdot Q-Q\cdot W_t):Q_t\mathrm{d}x+
\underbrace{ \int_{\Omega} (W \cdot Q_t-Q_t\cdot W):Q_t\mathrm{d}x}_{=0}
\nonumber\\
\leq& \tilde{C} \|\nabla u_t\|_{L^2} \|Q\|_{L^\infty} \|Q_t\|_{L^2}
\leq \varepsilon \|\nabla u_t\|_{L^2}^2
+\frac{\tilde{C}}{\varepsilon}\|Q_t\|_{L^2}^2.
\end{align}

In conclusion, by integrating (\ref{H2-Q-2}) over $[\tau,t]$ and combining estimates for $J_4-J_6$, we have
\begin{align}
\nonumber
&\frac{1}{2}\|Q_t(\cdot,t)\|_{L^2}^2+\Gamma L_1\int_\tau^t \|\nabla Q_t\|_{L^2}^2 \mathrm{d}s
\\
\leq & \frac{1}{2}\|Q_t(\cdot,\tau)\|_{L^2}^2+2\varepsilon\int_\tau^t(\|\nabla u_t\|_{L^2}^2+\|\nabla Q_t\|_{L^2}^2){\rm d}s+\frac{\tilde{C}}{\varepsilon}
\int_\tau^t(\| u_t\|_{L^2}^2+\| Q_t\|_{L^2}^2){\rm d}s.
\end{align}

\smallbreak

\noindent\textbf{Step 3. Estimates of $\|\nabla u\|_{L^2}^4$ and $\|\mathcal{H}^Q\|_{L^2}^4$.} We get by direct calculations that
\begin{align}\label{H1-Qt}
\nonumber
&\frac{1}{2} \frac{d}{dt}(\|\nabla u\|_{L^2}^4+\|\mathcal{H}^Q\|_{L^2}^4)
\\=&
2\|\nabla u\|_{L^2}^2 \int_{\Omega} \nabla u:\nabla u_t\mathrm{d}x
+2\|\mathcal{H}^Q\|_{L^2}^2 \int_{\Omega} \mathcal{H}^Q:\mathcal{H}^Q_t\mathrm{d}x
\nonumber\\
\leq & \tilde{C}( \|\nabla u\|_{L^2}^3\|\nabla u_t\|_{L^2}+\|\mathcal{H}^Q\|_{L^2}^3\|\mathcal{H}^Q_t\|_{L^2})
\nonumber\\
\leq &\varepsilon (\|\nabla u_t\|_{L^2}^2+
\|\mathcal{H}^Q_t\|_{L^2}^2)+\tilde{C}(\|\nabla u\|_{L^2}^6+\|\mathcal{H}^Q\|_{L^2}^6).
\end{align}

By integrating (\ref{H1-Qt}) over $[\tau,t]$, one obtains
\begin{align}
\nonumber
&\frac{1}{2}(\|\nabla u(\cdot,t)\|_{L^2}^4+\|\mathcal{H}^Q(\cdot,t)\|_{L^2}^4)
\\ \leq &
\frac{1}{2}(\|\nabla u(\cdot,\tau)\|_{L^2}^4+\|\mathcal{H}^Q(\cdot,\tau)\|_{L^2}^4)+\varepsilon \int_\tau^t(\|\nabla u_t\|_{L^2}^2+
\|\mathcal{H}^Q_t\|_{L^2}^2){\rm d}s+\frac{\tilde{C}}{\varepsilon} \int_\tau^t(\|\nabla u\|_{L^2}^6+\|\mathcal{H}^Q\|_{L^2}^6){\rm d}s.
\end{align}

\noindent\textbf{Step 4. Estimates of $\| u_t\|_{L^2}^2$ and $\|\nabla Q_t\|_{L^2}^2$.}
Taking the temporal derivative of $\eqref{eq-BE-H-new}_1$\footnote{There are two ways to understand the temporal derivative of \eqref{eq-BE-H-new}$_1$ at the beginning of Step 4. We mainly elaborate the first method.

The first method (Mollification): Denote $f_\epsilon\doteq f_\epsilon(x,\cdot)=\eta_\epsilon\star f(x,\cdot)$, where $\eta_\epsilon(\cdot)=\frac{1}{\epsilon}\eta\left(\frac{\cdot}{\epsilon}\right)$. Here $\eta$ is the standard mollifier in one dimension (time direction). For any given $\tau>0$, let $\epsilon\in(0,\tau]$. Taking convolution of both side of (1.25)$_1$, we have
\begin{eqnarray*} %\label{modification}
    (u_t)^\epsilon+(u\cdot\nabla u)^\epsilon+\nabla P^\epsilon=\mu\Delta u^\epsilon-(\nabla Q: \mathcal{H}^Q)^\epsilon+\nabla\cdot(Q\cdot H^Q-H^Q\cdot Q)^\epsilon,
\end{eqnarray*} in $\Omega\times(\tau,+\infty)$.
Then differentiating the above equations with respect to $t$, multiplying the resulting equations by $(u_t)^\epsilon$, integrating by parts over $\Omega$, and using the property for convolution ($\frac{d}{dt}(f\ast g)=\frac{d f}{dt}\ast g=f\ast \frac{d g}{dt}$), we get
\begin{eqnarray*} %\label{modification}
    %\label{t18}
    \nonumber&&\frac12\frac{d}{dt}\int_{\Omega}|({u}_t)^\epsilon|^2\mathrm{d}x+\mu\int_{\Omega}|\nabla({u}_t)^\epsilon|^2\mathrm{d}x
    \\&=&-\int_{\Omega}\partial_t(u\cdot\nabla u)^\epsilon\cdot({u}_t)^\epsilon \mathrm{d}x
    -\int_{\Omega}\partial_t(\nabla Q: \mathcal{H}^Q)^\epsilon\cdot(u_t)^\epsilon\mathrm{d}x -\int_{\Omega}\partial_t(Q\cdot H^Q-H^Q\cdot Q)^\epsilon:\nabla({u}_t)^\epsilon\mathrm{d}x,
\end{eqnarray*} Integrating over $(\tau,t)$ and one can obtain
\begin{eqnarray*} %\label{modification}
    \nonumber
    &&\frac12\int_{\Omega}|({u}_t)^\epsilon(\cdot,t)|^2\mathrm{d}x+\mu\int_\tau^t\int_{\Omega}|\nabla({u}_t)^\epsilon(\cdot,s)|^2\mathrm{d}x\mathrm{d}s
    \\&=& \nonumber
    \frac12\int_{\Omega}|({u}_t)^\epsilon(\cdot,\tau)|^2\mathrm{d}x-\int_\tau^t\int_{\Omega}\partial_t(u\cdot\nabla u)^\epsilon\cdot({u}_t)^\epsilon \mathrm{d}x\mathrm{d}s-\int_\tau^t\int_{\Omega}\partial_t(\nabla Q: \mathcal{H}^Q)^\epsilon\cdot(u_t)^\epsilon \mathrm{d}x\mathrm{d}s
    \\&&
    -\int_\tau^t\int_{\Omega}\partial_t(Q\cdot H^Q-H^Q\cdot Q)^\epsilon:\nabla({u}_t)^\epsilon \mathrm{d}x\mathrm{d}s.
\end{eqnarray*}
Let $\epsilon$ tend to zero, we have from the regularity \eqref{1.26} that
\begin{eqnarray*} %\label{modification}
    \nonumber
    &&\frac12\int_{\Omega}|{u}_t(\cdot,t)|^2\mathrm{d}x+\mu\int_\tau^t\int_{\Omega}|\nabla{u}_t(\cdot,s)|^2\mathrm{d}x\mathrm{d}s
    \\&=& \nonumber
    \frac12\int_{\Omega}|{u}_t(\cdot,\tau)|^2\mathrm{d}x-\int_\tau^t\int_{\Omega}\partial_t(u\cdot\nabla u)\cdot{u}_t \mathrm{d}x\mathrm{d}s-\int_\tau^t\int_{\Omega}\partial_t(\nabla Q: \mathcal{H}^Q)\cdot u_t \mathrm{d}x\mathrm{d}s-\int_\tau^t\int_{\Omega}\partial_t(Q\cdot H^Q-H^Q\cdot Q):\nabla{u}_t \mathrm{d}x\mathrm{d}s.
\end{eqnarray*}
 Therefore, one obtains (\ref{H2-u}).

The second method (Finite quotient scheme): For sufficiently small $h>0$, define $u^h(x,t)=\frac{u(x,t+h)-u(t)}{h}$, and then take $h\rightarrow 0^+$ (See [Page 1539, T. Huang and C.Y. Wang, Indiana U. Math. J., 65(5), 2016] for details).},
%\begin{align}\label{eq-utt}
%u_{i,tt}+u_t\cdot\nabla u_i+u\cdot\nabla u_{i,t}+\partial_i P_t=\mu\Delta u_{i,t}-\left(\partial_i Q_{kl}\mathcal{H}^Q_{kl}\right)_t+\partial_j\left(Q_{ik}\mathcal{H}^Q_{kj}-\mathcal{H}^Q_{ik} Q_{kj}\right)_t.
%\end{align}
computing the $L^2$ inner product of the resulting equations with $u_t$, and then using the fact $\nabla \cdot u = \nabla \cdot u_t = 0$, after integration by parts, we get
\begin{align}\label{H2-u}
    &\frac{1}{2}\|u_t(\cdot,t)\|_{L^2}^2 + \mu \int_\tau^t\|\nabla u_t(\cdot,s)\|_{L^2}^2{\rm d}s
    \nonumber\\
    =& \frac{1}{2}\|u_t(\cdot,\tau)\|_{L^2}^2 - \underbrace{\frac{1}{2} \int_\tau^t\int_{\Omega} u \cdot \nabla (|u_t|^2) \mathrm{d}x\mathrm{d}s}_{=0} - \int_\tau^t\int_{\Omega} (u_t \cdot \nabla) u \cdot u_t \mathrm{d}x\mathrm{d}s
     \nonumber\\
    &-\int_\tau^t\int_{\Omega} Q_{kl,it}\mathcal{H}^Q_{kl}u_{i,t}\mathrm{d}x\mathrm{d}s-\int_\tau^t\int_{\Omega} Q_{kl,i}\mathcal{H}^Q_{kl,t}u_{i,t}\mathrm{d}x\mathrm{d}s
    -
    \int_\tau^t\int_{\Omega} (Q\cdot H-H\cdot Q)_t :\nabla u_t \mathrm{d}x\mathrm{d}s
    \nonumber\\
    =& \frac{1}{2}\|u_t(\cdot,\tau)\|_{L^2}^2- \int_\tau^t\int_{\Omega} (u_t \cdot \nabla u) \cdot u_t \mathrm{d}x\mathrm{d}s
    -\int_\tau^t\int_{\Omega} Q_{kl,it}\mathcal{H}^Q_{kl}u_{i,t}\mathrm{d}x\mathrm{d}s
    \underbrace{-\int_\tau^t\int_{\Omega} Q_{kl,i} (\mathcal{H}^Q_{kl}-\widetilde{\mathcal{G}}_{kl})_t u_{i,t}\mathrm{d}x\mathrm{d}s}_{-\mathcal{A}_{21}}
    \nonumber\\ &
    -\int_\tau^t\int_{\Omega} Q_{kl,i}\widetilde{\mathcal{G}}_{kl,t} u_{i,t}\mathrm{d}x\mathrm{d}s
    -
    \int_\tau^t\int_{\Omega}(Q_{ik,t}\mathcal{H}^Q_{kj}-\mathcal{H}^Q_{ik}Q_{kj,t}) u_{i,jt} \mathrm{d}x\mathrm{d}s
    \nonumber\\
    &
    \underbrace{-
    \int_\tau^t\int_{\Omega}(Q_{ik}\mathcal{H}^Q_{kj,t}-\mathcal{H}^Q_{ik,t}Q_{kj}) u_{i,jt} \mathrm{d}x\mathrm{d}s }_{\tilde{\mathcal{A}}_{22}},
\end{align}
Taking the temporal derivative of \eqref{eq-BE-H-new}$_2$,
computing the $L^2$ inner product of the resultant with $L_1 \Delta Q_{ij,t}$ and then using the fact that $L_1 \Delta Q_{ij,t}=\mathcal{H}^Q_{ij,t}-\widetilde{\mathcal{G}}_{ij,t}$, one obtains
%(then $-L_1\int_{\Omega} H_t :\Delta Q_t\mathrm{d}x= -\int_{\Omega} |H_t|^2\mathrm{d}x +\int_{\Omega} H_t: F(Q)_t \mathrm{d}x$),
\begin{align}\label{H3-Q}
\nonumber
&\frac{L_1}{2}\|\nabla Q_t(\cdot,t)\|_{L^2}^2
+\Gamma \int_\tau^t\|\mathcal{H}^Q_t\|_{L^2}^2{\rm d}s
\\ \nonumber
= &\frac{L_1}{2}\|\nabla Q_t(\cdot,\tau)\|_{L^2}^2+\int_\tau^t\int_{\Omega} (u\cdot\nabla Q)_t : (\mathcal{H}^Q-\widetilde{\mathcal{G}})_t\mathrm{d}x{\rm d}s
\\ &\nonumber
+
\!\int_\tau^t\int_{\Omega} (Q\cdot W- W \cdot Q)_t :(\mathcal{H}^Q-\widetilde{\mathcal{G}})_t\mathrm{d}x{\rm d}s
+
\Gamma\! \int_\tau^t\int_{\Omega} \mathcal{H}^Q_t : \widetilde{\mathcal{G}}_t\mathrm{d}x{\rm d}s
\nonumber\\
=&\frac{L_1}{2}\|\nabla Q_t(\cdot,\tau)\|_{L^2}^2+\underbrace{\int_\tau^t\int_{\Omega} u_{i,t} Q_{kl,i} (\mathcal{H}^Q_{kl}-\widetilde{\mathcal{G}}_{kl})_t \mathrm{d}x{\rm d}s}_{\mathcal{A}_{21}}
+\int_\tau^t\int_{\Omega} (u\cdot\nabla) Q_t: (\mathcal{H}^Q-\widetilde{\mathcal{G}})_t\mathrm{d}x{\rm d}s
\nonumber\\
&+
\int_\tau^t\int_{\Omega} (Q_t\cdot W- W \cdot Q_t) :(\mathcal{H}^Q-\widetilde{\mathcal{G}})_t\mathrm{d}x{\rm d}s
+
\underbrace{\int_\tau^t\int_{\Omega} (Q\cdot W_t- W_t \cdot Q): \mathcal{H}^Q_t\mathrm{d}x{\rm d}s}_{\mathcal{A}_{22}}
\nonumber\\
&-
\int_\tau^t\int_{\Omega} (Q\cdot W_t- W_t \cdot Q) : \widetilde{\mathcal{G}}_t\mathrm{d}x{\rm d}s
+
\Gamma \! \int_\tau^t\int_{\Omega} \mathcal{H}^Q_t :\widetilde{\mathcal{G}}_t\mathrm{d}x{\rm d}s.
\end{align}
Notice it holds
\begin{align}
\mathcal{A}_{22}=&\int_\tau^t\int_{\Omega} (Q\cdot W_t- W_t \cdot Q): \mathcal{H}^Q_t\mathrm{d}x\mathrm{d}s=\frac{1}{2}\int_\tau^t\int_{\Omega}\left[Q_{ik}(u_{k,jt}-u_{j,kt})-(u_{i,k t}-u_{k,it})Q_{kj}\right] \mathcal{H}^Q_{ij,t}\mathrm{d}x\mathrm{d}s
\nonumber\\
=&\int_\tau^t\int_{\Omega} (Q_{ik}\mathcal{H}^Q_{jk,t}-\mathcal{H}^Q_{ik,t}Q_{jk} )u_{i,jt}\mathrm{d}x\mathrm{d}s=-\tilde{\mathcal{A}}_{22}.
\end{align}
By adding \eqref{H2-u} and \eqref{H3-Q} together, it holds that
\begin{align}\label{H2-u-H3-Q}
&\left(\frac{1}{2}\| u_t(\cdot,t)\|_{L^2}^2+\frac{L_1}{2} \|\nabla Q_t(\cdot,t)\|_{L^2}^2\right)
+\int_\tau^t\big( \mu\|\nabla u_t\|_{L^2}^2
+\Gamma  \|\mathcal{H}^Q_t\|_{L^2}^2\big){\rm d}s
\nonumber\\
=& \left(\frac{1}{2}\| u_t(\cdot,\tau)\|_{L^2}^2+\frac{L_1}{2} \|\nabla Q_t(\cdot,\tau)\|_{L^2}^2\right)
 - \!\int_\tau^t\int_{\Omega}  (u_t \cdot \nabla u) \cdot u_t \mathrm{d}x{\rm d}s
   \nonumber\\ &
   -\int_\tau^t\int_{\Omega} Q_{kl,it}\mathcal{H}^Q_{kl}u_{i,t}\mathrm{d}x{\rm d}s
-\int_\tau^t\int_{\Omega} Q_{kl,i}\widetilde{\mathcal{G}}_{kl,t} u_{i,t}\mathrm{d}x{\rm d}s
   -
    \!\int_\tau^t\int_{\Omega}(Q_{ik,t}\mathcal{H}^Q_{kj}-\mathcal{H}^Q_{ik}Q_{kj,t}) u_{i,jt} \mathrm{d}x{\rm d}s
     \nonumber\\
   &
+
\int_\tau^t\int_{\Omega} (u\cdot\nabla) Q_t :(\mathcal{H}^Q-\widetilde{\mathcal{G}})_t\mathrm{d}x{\rm d}s
+
\int_\tau^t\int_{\Omega} (Q_t\cdot W- W \cdot Q_t) :(\mathcal{H}^Q-\widetilde{\mathcal{G}})_t\mathrm{d}x{\rm d}s
\nonumber\\
&-
\int_\tau^t\int_{\Omega} (Q\cdot W_t- W_t \cdot Q) :\widetilde{\mathcal{G}}_t\mathrm{d}x{\rm d}s
+
\Gamma \! \int_\tau^t\int_{\Omega} \mathcal{H}^Q_t :\widetilde{\mathcal{G}}_t\mathrm{d}x{\rm d}s
\nonumber\\
:=& \left(\frac{1}{2}\| u_t(\cdot,\tau)\|_{L^2}^2+\frac{L_1}{2} \|\nabla Q_t(\cdot,\tau)\|_{L^2}^2\right)+\sum_{m=1}^{8} \int_\tau^tJJ_{m}(s){\rm d}s.
\end{align}

Note first that Lemma \ref{lem-bdd-Q} directly implies
\begin{align}\label{eq-delta-Q}
    \|\Delta Q_t\|_{L^2}\leq \tilde{C}\left(\|\mathcal{H}^Q_t\|_{L^2}+\|Q_t\|_{L^2}\right).
\end{align}
Next, let us estimate $JJ_1$ to $ JJ_{8}$ term by term. By using the H\"{o}lder inequality, \eqref{laplace-1}-\eqref{laplace-3}, \eqref{eq-delta-Q} and the Young inequality again,  one gets that
\begin{align*}
JJ_1\leq& \|u_t\|_{L^4}^2 \|\nabla u\|_{L^2}
\leq \tilde{C} \|u_t\|_{L^2}\|\nabla u_t\|_{L^2}\|\nabla u\|_{L^2}
\nonumber\\
\leq& \varepsilon \|\nabla u_t\|_{L^2}^2+\frac{\tilde{C}}{\varepsilon}\|\nabla u\|_{L^2}^2\|u_t\|_{L^2}^2;
\nonumber\\
%%%%%%%%%%%%%%%%%%%%%%%%%%%%%%%%%%%%
JJ_4\leq& \|Q_t\|_{L^\infty} \|\mathcal{H}^Q\|_{L^2}\|\nabla u_t\|_{L^2}
\leq \tilde{C} \|Q_t\|_{L^2}^{\frac{1}{2}}\|\Delta Q_t\|_{L^2}^{\frac{1}{2}}\|\mathcal{H}^Q\|_{L^2}\|\nabla u_t\|_{L^2}
\nonumber\\
\leq& \tilde{C} \|Q_t\|_{L^2}^{\frac{1}{2}}\left(\|\mathcal{H}^Q_t\|_{L^2}^{\frac{1}{2}}+\|Q_t\|_{L^2}^{\frac{1}{2}}\right)\|\mathcal{H}^Q\|_{L^2}\|\nabla u_t\|_{L^2}
\nonumber\\
\leq& \varepsilon( \|\nabla u_t\|_{L^2}^2+ \|\mathcal{H}^Q_t\|_{L^2}^2)+\frac{\tilde{C}}{\varepsilon}\|Q_t\|_{L^2}^2\|\mathcal{H}^Q\|_{L^2}^4+\frac{\tilde{C}}{\varepsilon}\|Q_t\|_{L^2}^2\|\mathcal{H}^Q\|_{L^2}^2;
\end{align*}
and by using the boundedness of $\|Q\|_{L^\infty}$ in \eqref{bdd-Q}, it holds that
\begin{align*}
JJ_2\leq& \|\nabla Q_t\|_{L^4}\|\mathcal{H}^Q\|_{L^2}\|u_t\|_{L^4}
\nonumber\\
\leq& \tilde{C}\|\nabla Q_t\|_{L^2}^{\frac{1}{2}} \|\Delta Q_t\|_{L^2}^{\frac{1}{2}}\|\mathcal{H}^Q\|_{L^2}
\|u_t\|_{L^2}^{\frac{1}{2}} \|\nabla u_t\|_{L^2}^{\frac{1}{2}}
\nonumber\\
\leq& \tilde{C} \|\nabla Q_t\|_{L^2}^{\frac{1}{2}} \|\mathcal{H}^Q_t\|_{L^2}^{\frac{1}{2}}\|\mathcal{H}^Q\|_{L^2}
\|u_t\|_{L^2}^{\frac{1}{2}} \|\nabla u_t\|_{L^2}^{\frac{1}{2}}+\tilde{C} \|\nabla Q_t\|_{L^2}^{\frac{1}{2}}\|Q_t\|_{L^2}^{\frac{1}{2}}\|\mathcal{H}^Q\|_{L^2}
\|u_t\|_{L^2}^{\frac{1}{2}} \|\nabla u_t\|_{L^2}^{\frac{1}{2}}
\nonumber\\
\leq& \varepsilon\|\mathcal{H}^Q_t\|_{L^2}\|\nabla u_t\|_{L^2}+\frac{\tilde{C}}{\varepsilon}\|\nabla Q_t\|_{L^2}\|\mathcal{H}^Q\|_{L^2}^2\|u_t\|_{L^2}
\nonumber\\
& +\varepsilon\|u_t\|_{H^1}^2+\frac{\tilde{C}}{\varepsilon}\|\nabla Q_t\|_{L^2}\|Q_t\|_{L^2}\|\mathcal{H}^Q\|_{L^2}^2
\nonumber\\
\leq& 2\varepsilon( \|u_t\|_{H^1}^2+ \|\mathcal{H}^Q_t\|_{L^2}^2)+\frac{\tilde{C}}{\varepsilon}\|\mathcal{H}^Q\|_{L^2}^2(\|u_t\|_{L^2}^2+\|Q_t\|_{H^1}^2 );
\nonumber\\
JJ_3\leq& \|u_t\|_{L^4}\|\nabla Q\|_{L^2}\|Q_t\|_{L^4}
\nonumber\\
\leq& \tilde{C}\|u_t\|_{L^2}^{\frac12}\|\nabla u_t\|_{L^2}^{\frac12}\|Q_t\|_{L^2}^{\frac12}\|\nabla Q_t\|_{L^2}^{\frac12}
\nonumber\\
\leq& \varepsilon\|u_t\|_{L^2}\|\nabla u_t\|_{L^2}+\frac{\tilde{C}}{\varepsilon}\|Q_t\|_{L^2}\|\nabla Q_t\|_{L^2}
\nonumber\\
\leq& \varepsilon\left(\|u_t\|_{H^1}^2+\|\nabla Q_t\|_{L^2}^2\right)+\frac{\tilde{C}}{\varepsilon}\|Q_t\|_{L^2}^2;
\nonumber\\
%%%%%%%%%%%%%%%%%%%%%%%%%%%%%%%%%%%%
JJ_5\leq& \tilde{C}\| u\|_{L^4} \|\nabla Q_t\|_{L^4} \|\Delta Q_t\|_{L^2}
\nonumber\\
\leq& \tilde{C}\|u\|_{L^2}^{\frac{1}{2}}\|\nabla u\|_{L^2}^{\frac{1}{2}} \|\nabla Q_t\|_{L^2}^{\frac{1}{2}}\|\Delta Q_t\|_{L^2}^{\frac{3}{2}}
\nonumber\\
\leq& \tilde{C}\|u\|_{L^2}^{\frac{1}{2}} \|\nabla u\|_{L^2}^{\frac{1}{2}} \|\nabla Q_t\|_{L^2}^{\frac{1}{2}}\left(\|\mathcal{H}^Q_t\|_{L^2}^{\frac{3}{2}}+\|Q_t\|_{L^2}^{\frac{3}{2}}\right)
\nonumber\\
\leq& \tilde{C}\|\nabla u\|_{L^2}^{\frac{1}{2}} \|\nabla Q_t\|_{L^2}^{\frac{1}{2}}\|\mathcal{H}^Q_t\|_{L^2}^{\frac{3}{2}}+\tilde{C}\|\nabla u\|_{L^2}\|\nabla Q_t\|_{L^2}\|Q_t\|_{L^2} \quad ({\rm the\ Poincar\acute{e}\ inequality})
\nonumber\\
\leq& \varepsilon \left(\|\mathcal{H}^Q_t\|_{L^2}^2+\|\nabla Q_t\|_{L^2}^2\right)+\tilde{C} (\|Q_t\|_{L^2}^2+\|\nabla u\|_{L^2}^2\|\nabla Q_t\|_{L^2}^2);
\nonumber\\
%%%%%%%%%%%%%%%%%%%%%%%%%%%%%%%%%%%%%%%%%%%%%%%%%%%
JJ_6\leq&\tilde{C}\| \nabla u\|_{L^2} \|\Delta Q_t\|_{L^2} \| Q_t\|_{L^\infty}
\nonumber\\
\leq& \tilde{C}\| \nabla u\|_{L^2}\|Q_t\|_{L^2}^{\frac{1}{2}}\|\Delta Q_t\|_{L^2}^{\frac{3}{2}}
\nonumber\\
\leq& \tilde{C}\| \nabla u\|_{L^2}\|Q_t\|_{L^2}^{\frac{1}{2}}\left(\|\mathcal{H}^Q_t\|_{L^2}^{\frac{3}{2}}+\|Q_t\|_{L^2}^{\frac{3}{2}}\right)
\nonumber\\
\leq& \varepsilon \|\mathcal{H}^Q_t\|_{L^2}^2+\frac{\tilde{C}}{\varepsilon} (\|Q_t\|_{L^2}^2+\|Q_t\|_{L^2}^2\|\nabla u\|_{L^2}^4+\|Q_t\|_{L^2}^2\|\nabla u\|_{L^2}^2);
\nonumber\\
%%%%%%%%%%%%%%%%%%%%%%%%%%%%%%%%%%%%%%%%%%%%%%%%%%%
JJ_7+JJ_8\leq&\tilde{C}(\| \nabla u_t\|_{L^2} \|Q\|_{L^\infty} +\|\mathcal{H}^Q_t\|_{L^2})\| Q_t\|_{L^2}(\|Q\|_{L^\infty}+\|Q\|_{L^\infty}^5)
\nonumber\\
\leq& \tilde{C}(\| \nabla u_t\|_{L^2}+\|\mathcal{H}^Q_t\|_{L^2}) \|Q_t\|_{L^2}
\leq \varepsilon (\|\nabla u_t\|_{L^2}^2+\|\mathcal{H}^Q_t\|_{L^2}^2) + \frac{\tilde{C}}{\varepsilon} \|Q_t\|_{L^2}^2.
\end{align*}
In conclusion, by substituting the estimates of $JJ_1$-$JJ_8$ into (\ref{H2-u-H3-Q}), one obtains
\begin{align}
&\left(\frac{1}{2}\| u_t(\cdot,t)\|_{L^2}^2+\frac{L_1}{2} \|\nabla Q_t(\cdot,t)\|_{L^2}^2\right)
+\int_\tau^t\big( \mu\|\nabla u_t(\cdot,s)\|_{L^2}^2
+\Gamma  \|\mathcal{H}^Q_t(\cdot,s)\|_{L^2}^2\big){\rm d}s
\nonumber\\
\leq &
\left(\frac{1}{2}\| u_t(\cdot,\tau)\|_{L^2}^2+\frac{L_1}{2} \|\nabla Q_t(\cdot,\tau)\|_{L^2}^2\right)+8\varepsilon\int_\tau^t (\|u_t(\cdot,s)\|_{H^1}^2+\|\mathcal{H}^Q_t(\cdot,s)\|_{L^2}^2+\|\nabla Q_t(\cdot,s)\|_{L^2}^2){\rm d}s
\nonumber\\
&
+\frac{\tilde{C}}{\varepsilon}\int_\tau^t\left(\|\nabla u(\cdot,s)\|_{L^2}^2+\|Q_t(\cdot,s)\|_{L^2}^2+\|\mathcal{H}^Q(\cdot,s)\|_{L^2}^2\right)\mathcal{M}(s){\rm d}s+\frac{\tilde{C}}{\varepsilon}\int_\tau^t\|Q_t(\cdot,s)\|_{L^2}^2{\rm d}s.
\end{align}

\noindent\textbf{Step 5. The Gronwall inequality.}
Now, combining the estimates from \textbf{Step 1} to \textbf{Step 4}, and then taking $\varepsilon$ small enough, one has
\beq \label{total}
    \nonumber
    \frac12\mathcal{M}(t)+\int_\tau^t\mathcal{D}(s)\mathrm{d}s
    &\leq& \nonumber
    \frac12\mathcal{M}(\tau)+
    \tilde{C}\int_\tau^t(\|\nabla u\|_{L^2}^2+\|\mathcal{H}^Q\|_{L^2}^2+\|Q_t\|_{L^2}^2)(s)\mathcal{M}(s){\rm d}s
    \\&&
    +\tilde{C}\int_\tau^t(\|\nabla u\|_{L^2}^2+\|\mathcal{H}^Q\|_{L^2}^2+\|Q_t\|_{L^2}^2)(s){\rm d}s,
\eeq
where
\begin{align*}
  \mathcal{D}(s)&:=\big(\|u_t\|_{L^2}^2+(\Gamma{L}_1+L_1)\|\nabla{Q}_t\|_{L^2}^2+\mu\|\nabla{u}_t\|_{L^2}^2+\Gamma\|\mathcal{H}^Q\|_{L^2}^2 \big)(s), \\
  \mathcal{M}(t)&:=\mu\|\nabla u\|_{L^2}^2+\Gamma\|\mathcal{H}^Q\|_{L^2}^2+\|Q_t\|_{L^2}^2+\|\nabla u\|_{L^2}^4+\|\mathcal{H}^Q\|_{L^2}^4+\|u_t\|_{L^2}^2+\|\nabla Q_t\|_{L^2}^2.
\end{align*}
Following the local existence result in Lemma \ref{local-existence} and Theorem 1.68 in \cite{Novotny}, we conclude that, for a short time $T^*$,
$$
u_t, \nabla Q_t\in L^2(0,T^*;H_{0,\sigma}^1)\cap H^1(0,T^*;H^{-1})\hookrightarrow C(0,T^*;L^2),
$$
after possibly being redefined on a set of measure zero. Then, let $\tau\rightarrow 0^+$ (take the subsequence if necessary), together with (\ref{compatibility}), we conclude that
the following inequality holds for smooth solutions $(u, Q)$ to problem \eqref{eq-BE-H-new}:
\begin{align}\label{eq-H1}
&\mathcal{M} (t) + 2\int_0^t\left[\|u_t\|_{L^2}^2+(\Gamma L_1+L_1)\|\nabla Q_t\|_{L^2}^2+ \mu\|\nabla u_t\|_{L^2}^2
+\Gamma  \|\mathcal{H}^Q_t\|_{L^2}^2\right](s)\mathrm{d}s
\nonumber\\
\leq& C_{\mathcal{E}_0}+\tilde{C}\int_0^t(\|\nabla u\|_{L^2}^2+\|\mathcal{H}^Q\|_{L^2}^2+\|Q_t\|_{L^2}^2)(s)\mathcal{M}(s)\mathrm{d}s+\tilde{C}\int_0^t(\|\nabla u\|_{L^2}^2+\|\mathcal{H}^Q\|_{L^2}^2+\|Q_t\|_{L^2}^2)(s){\rm d}s%\tag{3.18}
\end{align}
for any $t>0$, where $C_{\mathcal{E}_0}$ is a constant depending on $\| u_0 \|_{H^1}$, $\| Q_0 \|_{H^2}$, $\|\mathcal{E}(u_0,Q_0)\|_{L^2_\sigma\times H_0^1}$, and $\tilde{C}$.

To proceed, one can obtain (\ref{higher-order}) from \eqref{eq-H1}, the Gronwall inequality, and the following fact due to Lemma \ref{lem:basic_energy} and Lemma \ref{Q_t-lemma}:
\beq
    \int_0^t \left(\|Q_t\|_{L^2}^2+\left\|\mathcal{H}^Q\right\|_{L^2}^2+\|\nabla u\|_{L^2}^2\right)(s)\mathrm{d}s\leq \tilde{C}, \ \forall t>0.
\eeq

Finally, to prove (\ref{4.31}), we can
 use (\ref{BE-2d})$_2$, (\ref{Q-ellipitc}), the H\"{o}lder inequality, Lemma \ref{lem-bdd-Q} and the Cauchy inequality to get that,  for any $t>0$,
\begin{align} \label{elliptic}
    \nonumber
    \|\nabla^2Q\|_{L^2}\leq& \tilde{C}(\|\Delta Q\|_{L^2}+1)
    \\
    \leq& \nonumber
    \tilde{C}\left(\|Q_t\|_{L^2}+\|{u}\|_{L^4}\|\nabla Q\|_{L^4}+\|Q\|_{L^\infty}\|\nabla{u}\|_{L^2}+\|\mathcal{H}^Q\|_{L^2}+1\right)
    \\
    \leq& \nonumber
    \tilde{C}\left(\|Q_t\|_{L^2}+C\|{u}\|_{L^2}^{\frac12}\|\nabla{u}\|_{L^2}^{\frac12}\|\nabla Q\|_{L^2}^{\frac12}\|\nabla Q\|_{H^1}^{\frac12}
    +\|\nabla{u}\|_{L^2}+\|\mathcal{H}^Q\|_{L^2}+1\right)
    \\
    \leq& \nonumber
    \frac12\|\nabla^2 Q\|_{L^2}+C\|Q_t\|_{L^2}+C\|{u}\|_{L^2}^{\frac12}\|\nabla{u}\|_{L^2}^{\frac12}\|\nabla Q\|_{L^2}+C\|{u}\|_{L^2}\|\nabla{u}\|_{L^2}\|\nabla Q\|_{L^2}
    \\&
+C\|\nabla{u}\|_{L^2}+C\|\mathcal{H}^Q\|_{L^2}+1.
\end{align} Then we conclude from (\ref{higher-order}) and (\ref{elliptic}) that \beq
    \label{2dtheta1}
    \|\nabla^2 Q\|_{L^2}\leq C_{\mathcal{E}_0},\ \forall t>0.
\eeq
Then (\ref{4.31}) follows. Therefore, Lemma \ref{lem-H1} is proved.
\end{proof}

%%%%%%%%%%%%%%%%%%%%%%%%%%%%%%%%%%%%%%%%%%%%%%%%%%%%%%%%%%%%%%%%%%%%%%%%%%%%%%%%%%%%%%%%%%%%%%%%%%%
\subsection{Strong Elliptic Operator and Global Existence}
In this subsection, we focus on the terms about second order derivatives of $u$ with respect to spatial variables firstly and then obtain the existence of a global strong solution to system \eqref{eq-BE-2d}.
Let us introduce some elliptic estimates for the general Stokes operator in a bounded domain (See \cite{liu-wang,Solonikov,Wang-hj}).

\begin{lemma}\label{le:elliptic} {\rm (Elliptic estimates for the general Stokes operator)} Let $\Omega\subseteq \mathbb{R}^n$ $(n=2,3)$ be a bounded domain with smooth boundary. Assume that the tensor-valued function $\mathcal{A}^{ij}_{\alpha\beta}\in C(\bar{\Omega})\cap W^{1,6}(\Omega)$ for almost every $t\in(0,T)$, and there exist two positive constants $\Lambda>\lambda>0$ such that
\begin{align}
\lambda|\xi|^2\leq\mathcal{A}^{ij}_{\alpha\beta}(x)\xi^i_\alpha\xi^j_\beta\leq \Lambda|\xi|^2,
\end{align}
for any $\xi\in \mathbb{R}^{n\times n}$ and $x\in \bar{\Omega}$. Then for any $f\in L^2(\Omega)$, the system \beq\nonumber
    \begin{cases}
    \partial_\alpha(\mathcal{A}^{kj}_{\alpha\beta}\partial_\beta u_j)+\partial_k P=f_k,
    \\
    \partial_iu_i=0,\ \ u|_{\partial\Omega}=0,
    \end{cases}
\eeq for $k=1,2,\cdots,n$, has a unique strong solution $(u,P)$ such that
\beq
    \|u\|_{H^2}+\|\nabla P\|_{L^2}\leq \tilde{C}\left(1+\|\mathcal{A}\|_{W^{1,6}}^2\right)\|f\|_{L^2}.
\eeq
where $\tilde{C}$ depends only on the continuous modulus of $\mathcal{A}^{ij}_{\alpha\beta}$ and the geometric information of $\Omega.$
\end{lemma}

By the discussions in \cite{liu-wang}, (\ref{eq-BE-H-new})$_1$ can be rewritten as follows.
\beq
\begin{cases}
    \partial_i\left[\left(\delta^j_i\delta^l_k+\mathcal{A}^{kl}_{ij}(Q)\right)\partial_ju_l\right]+\partial_k\tilde{P}=\tilde{f}_k+\partial_tu_k,\\
    \nabla\cdot u=0,\\
    u|_{\partial\Omega}=0,
\end{cases}
\eeq with
\beq
    \tilde{f}=-\nabla\cdot\left\{\frac{1}{\Gamma}\left[Q\cdot\left(Q_t+u\cdot\nabla Q\right)-\left(Q_t+u\cdot\nabla Q\right)\cdot Q\right]\right\}+\nabla Q: \mathcal{H}^Q+u\cdot\nabla u,
\eeq
where $\mathcal{A}^{kl}_{ij}(Q):S_0^{(3)}\rightarrow \mathbb{R}$ is a smooth tensor value function and the operator $\left(\delta^j_i\delta^l_k+\mathcal{A}^{kl}_{ij}(Q)\right)$ satisfying the conditions in Lemma \ref{le:elliptic}. This directly yields that
\begin{align}
     \label{2.14}
     \nonumber
     \|u\|_{H^2} +\left\|\nabla \tilde{P}\right\|_{L^2}
     \leq &
     C_0(1+\|\mathcal{A}\|_{W^{1,6}}^2)\big(\|u_t\|_{L^2}+\|u\cdot\nabla u\|_{L^2} +\|\nabla Q: \mathcal{H}^Q\|_{L^2}
     \\
     &+\|\nabla\cdot\left[Q\cdot\left(Q_t+u\cdot\nabla Q\right)-\left(Q_t+u\cdot\nabla Q\right)\cdot Q\right]\|_{L^2}\big),
\end{align}
where $C_0$ is a positive constant depending on the domain $\Omega$, and the
modulus of continuity of $Q$ is defined as
\begin{equation}
    \label{omega}
    \omega(Q)=\max\limits_{x_1,x_2\in\Omega}|Q(x_1,t)-Q(x_2,t)|.
\end{equation}
Notice from the Sobolev embedding, Step $5$ in the proof of Lemma \ref{lem-H1} and (\ref{omega}) that
\begin{equation}
    \label{2.16}
    \omega(Q)\leq \tilde{C}\left(\|Q\|_{L^\infty(H^2)}+\|Q_t\|_{L^2(L^2)}\right)\leq C_{\mathcal{E}_0}.
\end{equation}
Meanwhile, we have from (\ref{4.31}) that
\begin{equation}
     \|\mathcal{A}\|_{W^{1,6}}\leq  \tilde{C}\|Q\|_{W^{1,6}}\leq \tilde{C}\|Q\|_{H^2}\leq C_{\mathcal{E}_0}.
\end{equation}
%\smallbreak
Moreover, we use (\ref{laplace-1})-(\ref{laplace-3}), the Young inequality, and Step $5$ in the proof of Lemma \ref{lem-H1} to obtain
\begin{align}
    \label{2.17}
    \|u\cdot\nabla u\|_{L^2}\leq& \tilde{C}\|u\|_{L^4}\|\nabla u\|_{L^4}\leq \tilde{C}\|u\|_{L^2}^{\frac12}\|\nabla u\|_{L^2}\|\Delta u\|_{L^2}^{\frac12}\leq \varepsilon\|u\|_{H^2}+\frac{C_{\mathcal{E}_0}}{\varepsilon},
    \\ \nonumber
    \|\nabla Q: \mathcal{H}^Q\|_{L^2}\overset{(\ref{eq-BE-H-new})}{\leq}& \tilde{C}\left(\|\nabla Q\|_{L^4}\|Q_t\|_{L^4}+\|u\|_{L^\infty}\|\nabla Q\|_{L^4}^2
    +\|Q\|_{L^\infty}\|\nabla u\|_{L^4}\|\nabla Q\|_{L^4}\right)
    \\
    \leq& \nonumber
    \tilde{C}\|\nabla Q\|_{L^2}^{\frac12}\left(\|\mathcal{H}^Q\|_{L^2}^{\frac12}+1\right)\|Q_t\|_{L^2}^{\frac12}\|\nabla Q_t\|_{L^2}^{\frac12}
    +\tilde{C}\|u\|_{L^2}^{\frac12}\|\Delta u\|_{L^2}^{\frac12}\|\nabla Q\|_{L^2}\left(\|\mathcal{H}^Q\|_{L^2}+1\right)
    \\& \nonumber
    +\tilde{C}\|\nabla u\|_{L^2}^{\frac12}\|\Delta u\|_{L^2}^{\frac12}\|\nabla Q\|_{L^2}^{\frac12}\big(\|\mathcal{H}^Q\|_{L^2}^{\frac12}+1\big)
    \\
    \leq&\varepsilon\|u\|_{H^2}+\frac{C_{\mathcal{E}_0}}{\varepsilon},
\end{align}
and
\begin{align}
    \nonumber
&\|\nabla\cdot\left[Q\cdot\left(Q_t+u\cdot\nabla Q\right)-\left(Q_t+u\cdot\nabla Q\right)\cdot Q\right]\|_{L^2}
    \\
    \leq& \nonumber
    \|\nabla Q\|_{L^4}\|{Q}_t\|_{L^4}+\|Q\|_{L^\infty}\|\nabla{Q}_t\|_{L^2}
    +\|{u}\|_{L^\infty}\|\nabla{Q}\|_{L^4}^2
    \\
    & \nonumber
    +\|{Q}\|_{L^\infty}\|\nabla{u}\|_{L^4}\|\nabla{Q}\|_{L^4} +\|{Q}\|_{L^\infty}\|{u}\|_{L^\infty}\|\nabla^2{Q}\|_{L^2}
    \\
    \leq& \tilde{C}\|\nabla Q\|_{L^2}^{\frac12}\big(\|\mathcal{H}^Q\|_{L^2}^{\frac12}+1\big)\|Q_t\|_{L^2}^{\frac12}\|\nabla Q_t\|_{L^2}^{\frac12}
    +\tilde{C}\|\nabla Q_t\|_{L^2}
    +\tilde{C}\|u\|_{L^2}^{\frac{1}{2}}\|\Delta u\|_{L^2}^{\frac12}
    \|\nabla Q\|_{L^2}\big(\|\mathcal{H}^Q\|_{L^2}+1\big)
    \nonumber\\
    &+\tilde{C}\|\nabla u\|_{L^2}^{\frac12} \|\Delta u\|_{L^2}^{\frac12}\|\nabla Q\|_{L^2}^{\frac12}\big(\|\mathcal{H}^Q\|_{L^2}^{\frac12}+1\big)
    +\tilde{C}\|u\|_{L^2}^{\frac{1}{2}}\|\Delta u\|_{L^2}^{\frac12}\big(\|\mathcal{H}^Q\|_{L^2}+1\big)
    \nonumber\\
    \leq&
    \varepsilon\|{u}\|_{H^2}+\frac{C_{\mathcal{E}_0}}{\varepsilon},
\end{align}
where $C_{\mathcal{E}_0}$ is defined in Lemma \ref{lem-H1}.
This directly implies by the definition of $\tilde{P}$ and choosing $\varepsilon>0$ sufficiently small that, for any $t>0$,
\begin{eqnarray} \label{uh2}
    \|u(\cdot,t)\|_{H^2}+\|\nabla \tilde{P}(\cdot,t)\|_{L^2}+\|\nabla P(\cdot,t)\|_{L^2}
    \leq C_{\mathcal{E}_0}.
\end{eqnarray}
%\smallbreak
Furthermore, by using (\ref{eq-BE-2d})$_2$ (or \eqref{eq-BE-H-new}$_2$), Lemmas \ref{nirenberg} and \ref{lem-H1}, one has for any $t>0$
\begin{align}
    \nonumber
    \|\nabla\Delta Q\|_{L^2}\leq &
    \|\nabla Q_t\|_{L^2}+\|\nabla{u}\|_{L^4}\|\nabla Q\|_{L^4}+\|{u}\|_{L^\infty}\|\nabla^2 Q\|_{L^2} +\|Q\|_{L^\infty}\|\nabla^2{u}\|_{L^2}+\left(1+\|Q\|_{L^\infty}^4\right)\|\nabla Q\|_{L^2}
    \\
    \leq& \nonumber
    \|\nabla Q_t\|_{L^2}+\|\nabla{u}\|_{H^1}\|\nabla Q\|_{H^1}+\|{u}\|_{H^2}\|\nabla^2Q\|_{L^2} +\|\nabla^2{u}\|_{L^2}+\|\nabla Q\|_{L^2}
    \\
    \leq&
    C_{\mathcal{E}_0},
\end{align}
which, together with standard elliptic estimates for inhomogeneous Dirichlet boundary conditions,  yields for any $t>0$
\begin{align}
\|\nabla Q\|_{H^2}\leq C(\|\nabla \Delta Q\|_{L^2}+\|Q_0\|_{H^\frac{5}{2}(\partial \Omega)})
\leq C_{\mathcal{E}_0}.
\end{align}
Similarly,  from the Poincar\'{e} inequality and Lemma \ref{lem-H1}, it holds that
\begin{align}
    \label{Q_tt}
    \nonumber
    &\int_0^t\|Q_{tt}\|_{L^2}^2{\rm d}s
    \\\leq& \nonumber
    \int_0^t\left(\|\mathcal{H}^Q_t\|_{L^2}^2+\|u_t\|_{L^4}^2\|\nabla Q\|_{L^4}^2+\|u\|_{L^\infty}^2\|\nabla Q_t\|_{L^2}^2+\|Q_t\|_{L^4}^2\|\nabla u\|_{L^4}^2+\|Q\|_{L^\infty}^2\|\nabla u_t\|_{L^2}^2\right){\rm d}s
    \\ \leq& \nonumber
    \int_0^t\left(\|\mathcal{H}^Q_t\|_{L^2}^2+\|u_t\|_{L^2}\|\nabla u_t\|_{L^2}\|\nabla Q\|_{H^1}^2+\|u\|_{H^2}^2\|\nabla Q_t\|_{L^2}^2
    \right.
    \\ &\nonumber
    \left. +\|Q_t\|_{L^2}\|\nabla Q_t\|_{L^2}\|\nabla u\|_{L^2}\|\nabla u\|_{H^1}+\|\nabla u_t\|_{L^2}^2\right){\rm d}s
    \\ \leq&
    C_{\mathcal{E}_0},
\end{align}
which together with \eqref{eq-BE-H-new}, the standard elliptic estimates also yields $\int_0^t\|\nabla^2 Q_{t}\|_{L^2}^2{\rm d}s\leq C_{\mathcal{E}_0}$.
\medskip

Combining all estimates above, we obtain
\begin{align}
      \nonumber
      &\|{u}\|_{L^\infty(0,\infty;H^2)}+\|{u}_t\|_{L^\infty(0,\infty;L^2)}+\|\nabla P\|_{L^\infty(0,\infty;L^2)}\leq C_{\mathcal{E}_0}, \\
      &
      \|Q\|_{L^\infty(0,\infty;H^2)}
      +
      \|\Delta Q\|_{L^\infty(0,\infty;H^1)}
      +
      \|Q_t\|_{L^\infty(0,\infty;H^1)}+\|Q_{tt}\|_{L^2(0,\infty;L^2)}+\|\nabla^2 Q_{t}\|_{L^2(0,\infty;L^2)}\leq C_{\mathcal{E}_0}. \label{2dup2}
\end{align}

\medskip

Based upon the a priori estimates \eqref{2dup2}, let us turn to the proof of existence part of Theorem  \ref{th:1.1}.
\medskip

{\bf Proof of Part (I) of Theorem \ref{th:1.1}}: It directly implies from (\ref{local}) and (\ref{BE-2d}) that
\begin{eqnarray}
    {u}_t\in L^\infty(0,T^*;L^2_\sigma),\ Q_t\in L^\infty(0,T^*;H^1).
\end{eqnarray} Then, combining previous global in time estimates \eqref{2dup2} and Lemma \ref{local-existence}, we obtain the existence of global strong solution with regularity (\ref{1.26}). Hence the existence in (I) of Theorem \ref{th:1.1} is proved.  \qed

%%%%%%%%%%%%%%%%%%%%%%%%%%%%%%%%%%%%%%%%%%%%%%%%%%%%%%%%%%%%%%%%%%%%%%%%%%%%%%%%%%%%%%%%%%%%%%%%%%%%%%%%%%%%%%%%%%%%%%%%%%%%%%%%
\medskip

\section{Preservation of the eigenvalue}

%\begin{thm}\label{main theorem}
%%For any $\mathbf{u}_0\in H_0^1(\Omega)$,
%%$\nabla\cdot\mathbf{u}_0=0$, $Q_0\in H^2(\Omega; \sS_0^{(3)})$ and
%%$\tilde{Q}\in H^\frac52(\partial\Omega)$,
%Let $(\mathbf{u}(x,t),
%Q(x,t))$ be the unique classical solution to the hydrodynamic system on $[0, T]$. If we further assume
%\begin{align}
%  &0\leq A\leq\frac{B^2}{24C}, \label{assumption-a}\\
%  &2(F-E)<E,                    \label{assumption-E}\\
%  &|D|\leq \frac{\big[2E-(F-E)\big]m}{3}, \qquad m\defeq \dfrac{B+\sqrt{B^2-24AC}}{12C}, \label{assumption-D}
%\end{align}
%and the initial data $Q_0$ and the boundary data  $\tilde{Q}$
%satisfy
%\begin{equation}\label{initial setting}
%\lambda_i(Q_0(x))\in\Big[-\frac{B+\sqrt{B^2-24AC}}{12C},\frac{B+\sqrt{B^2-24AC}}{6C}\Big],
%\qquad \forall x\in\Omega,\; 1\leq i\leq 3.
%\end{equation}
%Then for any $t\in (0,T]$ and
%$x\in\Omega$, the eigenvalues of $Q(x,t)$ stay in the same interval.
%\end{thm}
%

In this section, we give the proof of Part II of Theorem \ref{th:1.1}. For the sake of simplicity, we set
the eigenvalues of matrix $Q$
$$
  \lambda_i(x, t) \defeq\lambda_i(Q(x, t)), \quad 1\leq i\leq 3,
$$

We shall establish the eigenvalue preservation property on an arbitrary finite time interval $[0, T]$, from which the conclusion of Theorem~\ref{th:1.1} follows by a standard iteration argument. Since $Q\in S_0^{(3)}$, for all $(x, t)\in\bar\Omega\times [0, T]$ we have
\begin{equation}\label{eigsumzero}
 \lambda_1(x, t)+\lambda_2(x, t)+\lambda_3(x, t)=0.
\end{equation}

We note that in view of the approximation argument presented in the appendix of \cite{CXW19}, to prove the validity of Part II of Theorem \ref{th:1.1}, it suffices to assume that the global strong solution $Q$ obtained in Part I is a classical solution in the sense that
$$
  Q(x, t)\in C^{1,2}\big(\Omega\times(0, T) \big)\cap C\big(\bar\Omega\times [0, T]\big).
$$

{\bf Proof of Part (II) of Theorem \ref{th:1.1}:}
To begin with, we have (see, e.g., \cite{Nomizu}) for $1\leq i\leq 3$,
\begin{align*}\lambda_i(x, t)\in C(\bar\Omega\times[0, T]).
\end{align*}
%\begin{lemma}\label{continuous eigenvalue}
%For $1\leq i\leq 3$, $\lambda_i(x, t)\in C(\bar\Omega\times[0, T])$
%\end{lemma}
In the subsequent proof,  we shall divide it into two steps.

\medskip

\noindent{\bf Step 1.} Let
\begin{equation}\label{maximum point}
\lambda_1(x_0, t_0)=\displaystyle\max_{(x, t)\in {\bar\Omega}\times [0,
T]}\lambda_1(x, t).
\end{equation}
We shall show that $ \lambda_1(x_0, t_0) \leq
\dfrac{B+\sqrt{B^2-24AC}}{6C}. $ We prove by a contradiction
argument following the idea from \cite{CXW19}. Suppose
\begin{equation}\label{large assumption}
(x_0, t_0)\in\Omega \times (0, T], \;\mbox{and}\;\lambda_1(x_0,
t_0)>\frac{B+\sqrt{B^2-24AC}}{6C}.
\end{equation}
Let ${v}\in\mathbb{S}^2$ be the corresponding unit eigenvector,
such that $Q(x_0, t_0){v}=\lambda_1(x_0, t_0){v}$. Meanwhile,
we denote
$$
  f(x, t)=\langle Q(x, t){v}, {v}\rangle_{\mathbb{R}^3},
$$
then it is easy to check from \eqref{initial setting} and
\eqref{maximum point} that
\begin{equation}\label{maximum f}
f(x_0, t_0)=\displaystyle\max_{(x, t)\in {\bar\Omega}\times [0,
T]}f(x, t)
\end{equation}
Next, we take the matrix inner product of $Q$-equation
with ${v}{v}^t$ and evaluate the resultant at $(t_0,
x_0)$. Note that $u\cdot\nabla{f}=0$
$$
W_{ik}Q_{kj}{v}_i{v}_j=W_{ik}\big(Q_{kj}{v}_j\big){v}_i=\lambda_1W_{ik}{v}_k{v}_{i}=0,
$$
$$
Q_{ik}W_{kj}{v}_i{v}_j=\big(Q_{ik}{v}_i\big)W_{kj}{v}_j=\lambda_1W_{kj}{v}_k{v}_j=0
$$
 hence we get
\begin{align}
\partial_tf&=\Delta{f}-A\lambda_1-C\tr(Q^2)\lambda_1+B\Big[\lambda_1^2-\dfrac{\tr(Q^2)}{3}\Big]-\frac{2D}{5}\lambda_1\tr(Q^3)
-\frac{3D}{5}\tr(Q^2)\Big[\lambda_1^2-\dfrac{\tr(Q^2)}{3}\Big]\nonumber\\
&\qquad -E\tr^2(Q^2)\lambda_1-(F-E)\tr(Q^3)\Big[\lambda_1^2-\dfrac{\tr(Q^2)}{3}\Big]  \nonumber\\
&=\Delta{f}+\left\{-\lambda_1\big[A+C(\lambda_1^2+\lambda_2^2+\lambda_3^2)\big]+B\Big(\lambda_1^2-\dfrac{\lambda_1^2+\lambda_2^2+\lambda_3^2}{3}\Big)\right\} \nonumber\\
&\qquad-\frac{2D}{5}\lambda_1\tr(Q^3)-\frac{3D}{5}\tr(Q^2)\Big[\lambda_1^2-\dfrac{\tr(Q^2)}{3}\Big]-E\tr^2(Q^2)\lambda_1-(F-E)\tr(Q^3)\Big[\lambda_1^2-\dfrac{\tr(Q^2)}{3}\Big] \nonumber\\
&\defeq \Delta{f}+K_1+\cdots +K_5 \label{scalar equ}
\end{align}
at $(x_0, t_0)$, where we have used $\operatorname{tr} (Q^2) =\lambda_1^2+\lambda_2^2+\lambda_3^2$. It follows from \cite{CXW19} that
\begin{equation}
\partial_tf|_{(x_0, t_0)}\geq 0, \qquad \Delta{f}+K_1 \Big|_{(x_0, t_0)}<0,
\end{equation}
due to \eqref{large assumption}.
Hence it remains to show that
\begin{equation*}
K_2+\cdots +K_5 \Big|_{(x_0, t_0)}\leq 0
\end{equation*}
Note that
\begin{align}\label{identity-Q3}
  \tr(Q^3)=\lambda_1^3+\lambda_2^3-(\lambda_1+\lambda_2)^3=-3\lambda_1\lambda_2(\lambda_1+\lambda_2)
\end{align}
We discuss into the following two cases.

\smallskip

\noindent\textbf{Case 1: $\lambda_2\geq 0$.}

\smallskip

In this case $\tr(Q^3)\leq 0$, and since $\lambda_2\leq\lambda_1$, we see
\begin{align}
&-\tr(Q^3)=3\lambda_1\lambda_2(\lambda_1+\lambda_2)\leq 6\lambda_1^3, \label{estimate-1}\\
&2\lambda_1^2\leq\tr(Q^2)=2(\lambda_1^2+\lambda_2^2+\lambda_1\lambda_2)\leq 6\lambda_1^2, \label{estimate-2} \\
&-\lambda_1^2\leq \lambda_1^2-\dfrac{\tr(Q^2)}{3}\leq \frac{\lambda_1^2}{3}. \label{estimate-3}
\end{align}
As a consequence, it gives
\begin{align}
K_4&\leq -E(2\lambda_1^2)^2\lambda_1=-4E\lambda_1^5; \\
K_5&\leq
\begin{cases}
6(F-E)\lambda_1^3\frac{\lambda_1^2}{3}=2(F-E)\lambda_1^5 \quad \text{ if } F-E>0;
\\
6(E-F) \lambda_1^3 \lambda_1^2 =6(E-F) \lambda_1^5 \quad \text{ if } F-E\leq 0.
\end{cases} \nonumber\\
&\leq 6|E-F|\lambda_1^5.
\end{align}

To further estimate $K_2$ and $K_3$, we need to consider two different scenarios.

\smallskip

\noindent\textbf{Subcase 1.1: $D\geq 0$}: Using \eqref{estimate-1}-\eqref{estimate-3} we obtain
\begin{align}
K_2&\leq \frac{12D}{5}\lambda_1^4; \\
K_3&\leq \frac{3D}{5}\tr(Q^2)\lambda_1^2\leq \frac{18D}{5}\lambda_1^4,
\end{align}
hence we get
\begin{align}
K_2+\cdots +K_5\leq \lambda_1^4\big(-4E\lambda_1+6|F-E|\lambda_1+6D \big)\leq 0,
\end{align}
due to the fact that \eqref{assumption-D} yields
\begin{equation}
D\leq \frac{\big(2E-3|F-E|\big)}{3}\lambda_1
\end{equation}
at $(x_0, t_0)$.

\smallskip

\noindent\textbf{Subcase 1.2: $D<0$}: The estimates of $K_4$ and $K_5$ keep the same, and it follows from \eqref{identity-Q3} and \eqref{estimate-3} that
\begin{align}
K_2&=\frac{6D}{5}\lambda_1^2\lambda_2(\lambda_1+\lambda_2) \leq 0;    \\
K_3&\leq \frac{-3D}{5}\tr(Q^2)\frac{\lambda_1^2}{3}\leq -\frac{6D}{5}\lambda_1^4.
\end{align}
Hence
\begin{align}
K_2+\cdots +K_5\leq \lambda_1^4\Big(-4E\lambda_1+6|F-E|\lambda_1-\frac{6D}{5} \Big)\leq 0,
\end{align}
due to the fact that \eqref{assumption-D} yields
\begin{equation}
-D\leq \frac{5\big(2E-3|F-E|\big)}{3}(2m)<\frac{5\big(2E-3|F-E|\big)}{3}\lambda_1
\end{equation}
at $(x_0, t_0)$.

\smallskip

\noindent\textbf{Case 2: $\lambda_2< 0$.}

\smallskip

In this case, since $-\frac{\lambda_1}{2}\leq\lambda_2<0$, we see $\tr(Q^3)>0$ and
\begin{align}
0>-\tr(Q^3)&=3\lambda_1\lambda_2(\lambda_1+\lambda_2)=3\lambda_1\Big[(\lambda_2+\frac{\lambda_1}{2})^2-\frac{\lambda_1^2}{4} \Big]\geq -\frac{3}{4}\lambda_1^3,
\label{estimate-4} \\
\frac{3\lambda_1^2}{2}\leq\tr(Q^2)&=2(\lambda_1^2+\lambda_2^2+\lambda_1\lambda_2)=2\Big[(\lambda_2+\frac{\lambda_1}{2})^2+\frac{3\lambda_1^2}{4} \Big]<2\lambda_1^2,
\end{align}
%while direct computations also imply
%\begin{align}
%\tr(Q^2)=\lambda_1^2+\lambda_2^2+\lambda_3^2\geq \lambda_1^2+\frac{(\lambda_2+\lambda_3)^2}{2}\geq\frac{3\lambda_1^2}{2}. \label{estimate-5}
%\end{align}
As a consequence, we have
\begin{equation}
\frac{\lambda_1^2}{3}<\lambda_1^2-\dfrac{\tr(Q^2)}{3}\leq \frac{\lambda_1^2}{2}, \label{estimate-5}
\end{equation}
and henceforth
\begin{align}
K_4&\leq -\frac{9E}{4}\lambda_1^5;\\
K_5&\leq\begin{cases}
0, \quad &\mbox{if } F-E>0; \\
(E-F)\frac{3\lambda_1^3}{4}\frac{\lambda_1^2}{2}=\frac{3(E-F)}{8}\lambda_1^5, \quad &\mbox{if } F-E\leq 0.
\end{cases}  \nonumber\\
&\leq \frac{3|F-E|}{8}\lambda_1^5
\end{align}

\noindent\textbf{Subcase 2.1: $D\geq 0$.} In this case it is easy to check $K_2\leq 0$, $K_3 \leq 0$, which together with assumption \eqref{assumption-E} yields
$$
  K_2+\cdots + K_5\leq \frac{3\lambda_1^5}{16}(-3E+2|F-E|)<0.
$$

\noindent\textbf{Subcase 2.2: $D< 0$.} Using \eqref{estimate-4}-\eqref{estimate-5}, we conclude that
\begin{align}
K_2&\leq -\frac{3D}{10}\lambda_1^4; \\
K_3&\leq -\frac{3D}{10}\tr(Q^2)\lambda_1^2\leq -\frac{3D}{5}\lambda_1^4.
\end{align}
To sum up, we find that
\begin{align*}
K_2+\cdots + K_5\leq -\frac{9E}{4}\lambda_1^5+\frac{3|F-E|}{8}\lambda_1^5-\frac{9D}{10}\lambda_1^4
=-\frac{9}{2}\lambda_1^4\Big(\frac{E}{2}\lambda_1-\frac{|F-E|}{12}\lambda_1+\frac{D}{5}\Big)\leq 0,
\end{align*}
due to the fact that \eqref{assumption-D} yields
\begin{equation*}
-D\leq \frac{5}{2}\Big(E-\frac{|F-E|}{6}\Big)(2m)<\frac{5}{2}\Big(E-\frac{|F-E|}{6}\Big)\lambda_1.
\end{equation*}

In all, we conclude that
\begin{equation}\label{upper bound}
\lambda_1(x, t)\leq \frac{B+\sqrt{B^2-24AC}}{6C}, \quad\forall (x,
t)\in \Omega \times(0,T].
\end{equation}

\noindent{\bf Step 2.} Let
\begin{equation}\label{minimum point}
\lambda_3(x_0, t_0)=\displaystyle\min_{(x, t)\in {\bar\Omega} \times[0,
T] }\lambda_3(x, t).
\end{equation}
We shall show that
$$
\lambda_3(x_0, t_0) \geq
-\dfrac{B+\sqrt{B^2-24AC}}{12C}.
$$
We prove this again by a contradiction
argument. Suppose
\begin{equation}\label{small assumption}
(\tilde{x},\tilde{t})\in \Omega \times (0, T], \;\mbox{and}\;\lambda_3(\tilde{x},\tilde{t})<-\frac{B+\sqrt{B^2-24AC}}{12C}.
\end{equation}
Let ${w}\in\mathbb{S}^2$ be the corresponding unit eigenvector,
such that $Q(\tilde{x},\tilde{t}){w}=\lambda_3(\tilde{x},\tilde{t}){w}$. Meanwhile,
we denote
$$
  g(x, t)=\langle Q(x, t){w}, {w}\rangle_{\mathbb{R}^3},
$$
It is easy to check that
\begin{equation}\label{minimum g}
g(\tilde{x},\tilde{t})=\displaystyle\min_{(x, t)\in {\bar\Omega}\times [0,T]}g(x, t).
\end{equation}
Next, we take the matrix inner product of $Q$-equation
with ${w}{w}^t$ and evaluate the resultant at $(\tilde{x},\tilde{t})$. Similarly to the argument in Step 1, we obtain
\begin{align}
\partial_tg&=\Delta{g}-A\lambda_3-C\tr(Q^2)\lambda_3+B\Big[\lambda_3^2-\dfrac{\tr(Q^2)}{3}\Big]-\frac{2D}{5}\lambda_3\tr(Q^3)
-\frac{3D}{5}\tr(Q^2)\Big[\lambda_3^2-\dfrac{\tr(Q^2)}{3}\Big]\nonumber\\
&\qquad -E\tr^2(Q^2)\lambda_3-(F-E)\tr(Q^3)\Big[\lambda_3^2-\dfrac{\tr(Q^2)}{3}\Big]  \nonumber\\
&=\Delta{g}+\left\{-\lambda_3\big[A+C(\lambda_1^2+\lambda_2^2+\lambda_3^2)\big]+B\Big(\lambda_3^2-\dfrac{\lambda_1^2+\lambda_2^2+\lambda_3^2}{3}\Big)\right\} \nonumber\\
&\qquad-\frac{2D}{5}\lambda_3\tr(Q^3)-\frac{3D}{5}\tr(Q^2)\Big[\lambda_3^2-\dfrac{\tr(Q^2)}{3}\Big]-E\tr^2(Q^2)\lambda_3-(F-E)\tr(Q^3)\Big[\lambda_3^2-\dfrac{\tr(Q^2)}{3}\Big] \nonumber\\
&\defeq \Delta{g}+M_1+\cdots +M_5. \label{scalar equ 2}
\end{align}
Following the proof in \cite{CXW19} we know
\begin{equation}
\partial_tg|_{(\tilde{x},\tilde{t})}\leq 0, \qquad \Delta{g}+M_1 \Big|_{(\tilde{x},\tilde{t})}>0,
\end{equation}
due to \eqref{small assumption}.
Henc e it remains to show that
\begin{equation*}
M_2+\cdots +M_5 \Big|_{(\tilde{x},\tilde{t})}\geq 0.
\end{equation*}
We discuss it into the following two cases.

\smallskip

\noindent\textbf{Case 1: $\lambda_2\leq 0$.}

\smallskip

In this case, we know that
\begin{align}
0\leq &\tr(Q^3)=-3\lambda_2\lambda_3(\lambda_2+\lambda_3)\leq -6\lambda_3^3, \label{estimate-6}\\
2\lambda_3^2\leq &\tr(Q^2)=\lambda_1^2+\lambda_2^2+\lambda_3^2=2(\lambda_2^2+\lambda_3^2+\lambda_2\lambda_3)\leq 6\lambda_3^2, \\
-\lambda_3^2\leq &\lambda_3^2-\frac13\tr(Q^2)\leq\frac{\lambda_3^2}{3}, \label{estimate-7}
\end{align}
and correspondingly it gives
\begin{align}
M_4&=-E\tr^2(Q^2)\lambda_3\geq -E(2\lambda_3^2)^2\lambda_3=-4E\lambda_3^5; \\
M_5&=-(F-E)\tr(Q^3)\Big[\lambda_3^2-\frac13\tr(Q^2)\Big] \nonumber\\
&\geq
\begin{cases}
-(F-E)\tr(Q^3)\frac{\lambda_3^2}{3}\geq 2(F-E)\lambda_3^5, &\quad\mbox{if } F-E\geq 0 \\
 -(F-E)\tr(Q^3)(-\lambda_3^2)\geq -6(F-E)\lambda_3^5    &\quad\mbox{if } F-E< 0
\end{cases}  \nonumber\\
&\geq 6|F-E|\lambda_3^5
\end{align}

To estimate $M_2$ and $M_3$, we need to consider the following two scenarios.

\smallskip

\noindent\textbf{Subcase 1.1: $D\leq 0$.}

\smallskip

By \eqref{estimate-6} to \eqref{estimate-7} we find that
\begin{align}
M_2&=-\frac{2D}{5}\lambda_3\tr(Q^3)\geq \frac{12D}{5}\lambda_3^4;  \\
M_3&=-\frac{3D}{5}\tr(Q^2)\Big[\lambda_3^2-\frac13\tr(Q^2)\Big]\geq-\frac{3D}{5}\tr(Q^2)(-\lambda_3^2)\geq\frac{18}{5}\lambda_3^4.
\end{align}
Thus we obtain
\begin{align}
M_2+\cdots+M_5\geq 6D\lambda_3^4-4E\lambda_3^5+6|F-E|\lambda_3^5=2\lambda_3^4\big(-2E\lambda_3+3|F-E|\lambda_3+3D \big)\geq 0,
\end{align}
due to the fact that \eqref{assumption-D} implies
$$
  -D\leq\frac{\big(2E-3|F-E|\big)}{3}m<\frac{-\lambda_3\big(2E-3|F-E|\big)}{3}
$$
at $(\tilde{x},\tilde{t})$.

\smallskip

\noindent\textbf{Subcase 1.2: $D> 0$.}

\smallskip

We infer from \eqref{estimate-6} to \eqref{estimate-7} that
\begin{align}
M_2&\geq 0; \\
M_3&=-\frac{3D}{5}\tr(Q^2)\Big[\lambda_3^2-\frac13\tr(Q^2)\Big]\geq -\frac{3D}{5}\tr(Q^2)\frac{\lambda_3^2}{3}\geq -\frac{6D}{5}\lambda_3^4.
\end{align}
Thus we obtain
\begin{align}
M_2+\cdots+M_5\geq -\frac{6D}{5}\lambda_3^4-4E\lambda_3^5+6|F-E|\lambda_3^5=2\lambda_3^4\Big(-2E\lambda_3+3|F-E|\lambda_3-\frac{3D}{5} \Big)\geq 0,
\end{align}
due to the fact that \eqref{assumption-D} implies
$$
  D\leq\frac{\big(2E-3|F-E|\big)}{3}m<\frac{-5\lambda_3\big(2E-3|F-E|\big)}{3}
$$
at $(\tilde{x},\tilde{t})$.

\smallskip

\noindent\textbf{Case 2: $\lambda_2>0$.}

\smallskip

In this case, since $0<\lambda_2\leq -\frac{\lambda_3}{2}$, we have
\begin{align}
0<-&\tr(Q^3)=3\lambda_2\lambda_3(\lambda_2+\lambda_3)=3\lambda_3\Big[\Big(\lambda_2+\frac{\lambda_3}{2}\Big)^2-\frac{\lambda_3^2}{4} \Big]\leq -\frac{3}{4}\lambda_3^3,
\label{estimate-8}\\
\frac{3}{2}\lambda_3^2\leq &\tr(Q^2)=2(\lambda_2^2+\lambda_3^2+\lambda_2\lambda_3)=2\Big[\Big(\lambda_2+\frac{\lambda_3}{2}\Big)^2+\frac{\lambda_3^2}{4} \Big]
<2\lambda_3^2, \\
\frac13\lambda_3^2\leq &\lambda_3^2-\frac13\tr(Q^2)\leq\frac{1}{2}\lambda_3^2. \label{estimate-9}
\end{align}
And correspondingly we have
\begin{align}
M_4&=-E\tr^2(Q^2)\lambda_3\geq -E\frac{9}{4}\lambda_3^4\lambda_3=-\frac{9E}{4}\lambda_3^5; \\
M_5&=-(F-E)\tr(Q^3)\Big[\lambda_3^2-\frac13\tr(Q^2)\Big] \nonumber\\
&\geq
\begin{cases}
-(F-E)\tr(Q^3)\frac{\lambda_3^2}{3}>0, &\quad\mbox{if } F-E>0 \\
-(F-E)\tr(Q^3)\frac{\lambda_3^2}{2}\geq -(F-E)\frac{3}{8}\lambda_3^5     &\quad\mbox{if } F-E \leq 0
\end{cases} \nonumber\\
&\geq \frac{3|F-E|}{8}\lambda_3^5.
\end{align}

To estimate $M_2$ and $M_3$, we need to consider the following two scenarios.

\smallskip

\noindent\textbf{Subcase 2.1: $D\leq 0$.}

\smallskip

It is easy to check $M_2\geq 0$, $M_3\geq 0$, thus it follows from \eqref{assumption-E} that
$$
  M_2+\cdots+M_5\geq -\frac{9E}{4}\lambda_3^5+\frac{3|F-E|}{8}\lambda_3^5\geq -\frac{3}{16}\lambda_3^5\big(3E-2|F-E|\big) \geq 0.
$$

\smallskip

\noindent\textbf{Subcase 2.2: $D\geq 0$.}

\smallskip

It follows from \eqref{estimate-8} to \eqref{estimate-9} that
\begin{align}
M_2&=-\frac{2D}{5}\lambda_3\tr(Q^3)\geq -\frac{2D}{5}\lambda_3\Big(\frac{3}{4}\lambda_3^3\Big)=-\frac{3D}{10}\lambda_3^4; \\
M_3&=-\frac{3D}{5}\tr(Q^2)\Big[\lambda_3^2-\frac13\tr(Q^2)\Big]\geq  -\frac{3D}{5}\tr(Q^2)(2\lambda_3^2)\geq -\frac{3D}{5}\lambda_3^4.
\end{align}
Thus we obtain
\begin{align}
M_2+\cdots+M_5\geq -\frac{9D}{10}\lambda_3^4-\frac{9E}{4}\lambda_3^5+\frac{3|F-E|}{8}\lambda_3^5
=\frac{9}{2}\lambda_3^4\Big(-\frac{E}{2}\lambda_3+\frac{|F-E|}{12}\lambda_3-\frac{D}{5}\Big)\geq 0,
\end{align}
due to the fact that \eqref{assumption-D} implies
$$
  D\leq -\frac{5}{2}\Big(E-\frac{|F-E|}{6}\Big)(-m)<-\frac{5}{2}\Big(E-\frac{|F-E|}{6}\Big)\lambda_3
$$
at $(\tilde{x},\tilde{t})$.

In all, we conclude that
\begin{equation}\label{lower bound}
\lambda_3(x, t)\geq -\frac{B+\sqrt{B^2-24AC}}{12C}, \quad\forall\ (x, t)\in \Omega\times(0,T],
\end{equation} which complete the proof.
 \qed

\bigskip
{\bf{Acknowledgment:}} Huang is partially supported by National Natural Science Foundation of China (No. 11971357) and the Natural Science Foundation of Guangdong Province (No. 2023A1515010213). Liu is partially supported by the National Natural Science Foundation of China (Nos.12571252, 11401202), and the Natural Science Foundation of Hunan Province (No. 2023JJ10059). Xu is partially supported by the NSF grant DMS-2307525.

\bigskip
{\bf{Data availability:}}
The manuscript has no associated data.

\bigskip
{\bf{Conflict of interest:}}
The authors declare that they have no conflict of interest.

\end{document}